\documentclass[11pt,a4paper]{article}

\usepackage[margin=1in]{geometry}
\usepackage[T1]{fontenc}
\usepackage[utf8]{inputenc}
\usepackage{lmodern}
\usepackage{microtype}
\usepackage{setspace}
\usepackage{amsmath,amssymb,amsthm,mathtools}
\usepackage{bm}
\usepackage{mathrsfs}
\newcommand{\dd}{\mathop{}\!\mathrm{d}}
\usepackage{enumitem}
\usepackage{graphicx}
\usepackage{booktabs}
\usepackage{xcolor}
\usepackage[colorlinks=true,linkcolor=blue!55!black,
citecolor=red,urlcolor=blue!55!black]{hyperref}
\allowdisplaybreaks[1]
\numberwithin{equation}{section}
\theoremstyle{plain}
\newtheorem{theorem}{Theorem}[section]
\newtheorem{lemma}[theorem]{Lemma}
\newtheorem{proposition}[theorem]{Proposition}
\newtheorem{corollary}[theorem]{Corollary}

\theoremstyle{definition}
\newtheorem{assumption}[theorem]{Assumption}
\newtheorem{definition}[theorem]{Definition}
\newtheorem{example}[theorem]{Example}

\theoremstyle{remark}
\newtheorem{remark}{Remark}[section]

\hypersetup{pdftitle={Optimal Stopping of Controlled Hawkes Jump-Diffusions with an Application to Optimal Exit},
pdfauthor={Jun Li and Chun Wang}}

\title{Optimal Stopping of Controlled Hawkes Jump-Diffusions\\
with an Application to Optimal Exit %
\thanks{Supported in part by the National Natural Science Foundation of China
under Grant 12361029.}}
\author{
Jun Li\thanks{Corresponding author:
\texttt{junli@lut.edu.cn}.}\hspace{0.65em}and Chun Wang\\[1ex]
\small Department of Applied Mathematics, Lanzhou University of Technology,\\
\small Lanzhou 730050, China
}
\date{}
\begin{document}
\maketitle
\setlength{\abovedisplayskip}{8pt plus 2pt minus 4pt}
\setlength{\belowdisplayskip}{8pt plus 2pt minus 4pt}

\begin{abstract}
We study finite-horizon optimal stopping for a controlled jump-diffusion
driven by a Brownian motion and a Hawkes random measure with an
exponential kernel. For almost every mark, we require only continuity
of the jump amplitude in time, state and control. A coupling argument
yields stability of the paths in probability, uniformly over controls,
without growth bounds on the jump amplitude or moment conditions on
the marks. For bounded continuous rewards we establish a dynamic
programming principle in which the intermediate time may depend on
both the control and the proposed stopping time. We construct a
coercive function whose jump increments admit an integrable upper
bound. Using this function for both localization and comparison, we
characterize the value function as the unique bounded continuous
viscosity solution of an obstacle problem.

In a firm's exit problem, stronger self-excitation enlarges the
stopping region and may induce immediate exit without changing
the law of the next shock. At a nondegenerate
critical state, the continuation premium is of order $(T-t)^{3/2}$
near maturity. The length of the interval of immediate exit grows
quadratically as self-excitation rises above its critical level.
A Brownian control and stopping problem determines both leading
coefficients. When several efforts maximize the instantaneous gain,
switching between them can strictly increase the leading term of the premium.
\end{abstract}



\setcounter{section}{0}

\section{Introduction}

After an earthquake, two firms face the same distribution of the
time and severity of the next shock. They have the same operating
performance and would recover the same amount on closing their plants.
They differ only in how much a shock raises the risk of further shocks.
Can it be optimal for one firm to exit immediately and for the other
to continue?

We study finite-horizon optimal stopping for a controlled
jump-diffusion driven by a Brownian motion and a Hawkes random
measure. In the exit problem, precautions taken before a shock
determine how much of the loss the firm can avoid. The firm may
exit upon observing the loss and the new intensity.

For optimal stopping and the viscosity approach to stochastic
control, see Peskir and Shiryaev~\cite{PeskirShiryaev2006} and
Fleming and Soner~\cite{FlemingSoner2006}, respectively.
For controlled jump-diffusions, Pham~\cite{Pham1998} establishes
a dynamic programming principle (DPP) and characterizes the value
function as a viscosity solution of an obstacle problem
(see also \O{}ksendal and Sulem~\cite{OksendalSulem2019}).
Chen~et~al.~\cite{ChenSongYiYin2013} give verification theorems
under Sobolev regularity. For a DPP with expectation constraints,
see Bayraktar and Yao~\cite{BayraktarYao2024}.

In a Hawkes process each arrival raises the intensity of subsequent
arrivals~\cite{Hawkes1971,LaubLeeTaimre2021}. Chen and Bian~\cite{ChenBian2021}
study dividend payments under self-exciting claims. Ga\"igi
et al.~\cite{GaigiEtAl2025} use a marked Hawkes process to model
clusters of disasters in a harvesting problem. For a general Hawkes
kernel, Wang and Pang~\cite{WangPang2026} determine when to dispatch
orders by keeping track of the ages of past arrivals. Agostino and
Mastrolia~\cite{AgostinoMastrolia2026} combine singular control with
stopping, leading to a variational inequality with gradient constraints.

In the regime-switching models of Pemy~\cite{Pemy2014} and Shao and
Tian~\cite{ShaoTian2021}, the current regime is part of the state.
For an exponential Hawkes kernel we include the current intensity.
The mean-square estimate used by Shao and Tian may fail even for
the intensity alone. Indeed, two processes starting from nearby
intensities may accept different points of the same Poisson random
measure. An unmatched arrival affects the acceptance of subsequent
points, and one may stop at that very arrival.

As in Li, Wang and Xi~\cite{LiWangXi}, we couple the two processes
by thinning the same Poisson random measure. Until the first unmatched
arrival the difference between the intensities decays exponentially. At a common
arrival a small difference between the states may be greatly
amplified. On compact sets we estimate the probability of encountering
a mark for which the oscillation of the jump amplitude is large.
Continuity for almost every mark suffices to obtain stability in
probability uniformly over controls, without any moment condition
on the marks. For bounded continuous rewards we obtain continuity
of the value function and a DPP in which the intermediate time may
depend on both the control and the proposed stopping time.

Without a growth bound on the jump amplitude, the quadratic
localization used by Pham~\cite{Pham1998} may lead to an infinite
jump integral. Even logarithmic growth may be too fast. We construct
a smooth coercive function whose positive increments at jumps admit
an integrable bound. Using this function for both localization and
comparison, we characterize the value function as the unique bounded
continuous viscosity solution of the obstacle problem. We require
neither uniform ellipticity nor subcriticality.

For optimal exit under demand uncertainty and in the presence of
downward jumps, see Alvarez~\cite{Alvarez1999} and
Yamazaki~\cite{Yamazaki2015}, respectively. Chen and Yi~\cite{ChenYi2012}
combine singular control and stopping over a finite horizon.
Pham~\cite[Proposition~5.1]{Pham1997} studies the effect of the jump
intensity on an American put boundary. For the two firms above,
the current intensity is the same. Stronger self-excitation leaves
the law of the next shock unchanged but raises the cost of removing
equipment at that shock. This reduces the instantaneous gain from
waiting even if the firm can avoid the entire production loss.
We show that the stopping region expands. Under a condition on
operating returns, there is an open set of states near maturity
where the firm facing stronger self-excitation exits immediately
and the other continues.

At a critical state the maximal instantaneous gain from waiting
vanishes. A Brownian stopping problem arises in the analysis of
American options near maturity~\cite{BouselmiLamberton2016,LambertonVilleneuve2003}.
Here the limiting problem also involves a control. The firm may
switch among the efforts attaining the maximum at the critical state.
Under a nondegeneracy condition, the optimal total gain determines
the leading term of the continuation premium, whereas the optimal
gain per unit of expected operating time determines the quadratic
growth of the exit interval as self-excitation increases beyond its
critical level (Theorem~\ref{thm:sharp}). In Example~\ref{ex:active-efforts}
switching yields a strictly larger leading coefficient for the
premium than any constant effort.

The rest of the paper is organized as follows.
Section~\ref{sec:problem} introduces the model and the localization
function. In Section~\ref{sec:characterization} we prove continuity
of the value function, establish the DPP and derive the viscosity
inequalities. Section~\ref{sec:comparison} is devoted to comparison
and uniqueness. Section~\ref{sec:application} studies optimal exit
and the behavior of the exit threshold near maturity.

\section{Problem formulation and preliminary results}
\label{sec:problem}

Throughout the paper we use $\mathbb R^+=(0,\infty)$ and
$r^\pm=\max\{\pm r,0\}$ for $r\in\mathbb R$.
We write $|\cdot|$ for the Euclidean norm, $B_r(x)$ for the open
ball of radius $r$ about $x$ and $\overline B_r(x)$ for its closure.
For a matrix $A$, we denote its Hilbert--Schmidt and operator norms
by $\|A\|_{\mathrm{HS}}=(\operatorname{tr}(AA^\top))^{1/2}$ and
$\|A\|_{\mathrm{op}}=\sup_{|e|=1}|Ae|$, respectively.
For a topological space $D$, let $\mathcal B(D)$ be its Borel
$\sigma$-field and $C(D)$ the space of real-valued continuous
functions on $D$. We write $C_b(D)=\{q\in C(D):\|q\|_\infty<\infty\}$,
where $\|q\|_\infty=\sup_{x\in D}|q(x)|$. As usual, $L^p(D,\mathfrak m)$,
or $L^p(\mathfrak m)$, denotes the space of $p$-integrable functions
modulo $\mathfrak m$-a.e.\ equality, $1\leq p<\infty$.
The positive constant $C$
may vary from line to line.

Fix $T,\alpha,\lambda_\infty\in\mathbb R^+$ and $\beta\geq0$.
Let $m$ be a probability measure on $(E,\mathcal B(E))$, where
$E$ is a Polish space.
Let $W$ be a standard $d$-dimensional Brownian motion and $\Pi$
an independent Poisson random measure on
$[0,\infty)\times E\times\mathbb R^+$ with intensity
$\dd t\,m(\dd z)\,\dd\theta$.

Given $(s,\lambda)\in[0,T]\times\mathbb R^+$, we construct the
Hawkes random measure $N$ by predictable thinning of $\Pi$,
cf.~Br\'emaud and Massouli\'e~\cite[Lemma~3, (13)]{BremaudMassoulie1996}.
More precisely,
\begin{equation}\label{eq:hawkes}
 N(\dd t,\dd z)
 =\int_0^\infty\mathbf1_{\{\theta\leq\Lambda_{t-}\}}
 \Pi(\dd t,\dd z,\dd\theta),\qquad s<t\leq T,
\end{equation}
where $\Lambda=(\Lambda_t)_{s\leq t\leq T}$ is the c\`adl\`ag
intensity process satisfying
\begin{equation}\label{eq:hawkes-intensity}
 \dd\Lambda_t
 =\alpha(\lambda_\infty-\Lambda_{t-})\,\dd t
 +\beta\,\dd N_t,\qquad \Lambda_s=\lambda.
\end{equation}
Here $N_t=N((s,t]\times E)$ denotes the number of arrivals in
$(s,t]$. Each arrival increases the intensity by $\beta$, whereas
between arrivals the intensity reverts to $\lambda_\infty$ at
rate $\alpha$. For $x\in\mathbb R^n$, the controlled state
equation is
\begin{equation}\label{eq:state}
 \dd X_t=g(t,X_{t-},u_t)\,\dd t+\sigma(t,X_{t-},u_t)\,\dd W_t
 +\int_E\gamma(t,X_{t-},u_t,z)N(\dd t,\dd z),\quad X_s=x,
\end{equation}
in which $u=(u_t)_{s\leq t\leq T}$ is a predictable control process
taking values in a nonempty compact metric space $U$.
We write $X^u$ when the dependence on $u$ needs to be
emphasized. For given driving noises and initial intensity, the
control may affect the jump sizes but leaves the arrival times and
marks unchanged.

To restart the system in Section~\ref{sec:characterization}, we
work on the canonical product space
\[
 (\Omega,\mathcal F^{\mathrm{raw}},\mathbb P)
 =(\Omega_W\times\Omega_\Pi,\,
   \mathcal F_W\otimes\mathcal F_\Pi,\,
   \mathbb P_W\otimes\mathbb P_\Pi),
\]
where $\Omega_W$ consists of continuous paths $\omega_W:[0,\infty)\to
\mathbb R^d$ starting at zero and $\Omega_\Pi$ of counting measures
$\pi$ on $[0,\infty)\times E\times\mathbb R^+$ with no points at time zero
and $\pi((0,k]\times E\times(0,k])<\infty$ for each integer $k\geq1$.
Here $\mathcal F_W$ and $\mathcal F_\Pi$ are generated by the
coordinate evaluations $\omega_W\mapsto\omega_W(t)$ and $\pi\mapsto\pi(A)$ for
Borel $A$, respectively. The measures $\mathbb P_W$ and $\mathbb P_\Pi$ are the
Wiener and Poisson laws specified above. We write $\mathcal F$ for
the $\mathbb P$-completion of $\mathcal F^{\mathrm{raw}}$.

The controller also observes the points of $\Pi$ rejected in
\eqref{eq:hawkes}. More precisely, we use the usual augmentation
$\mathbb F^s=(\mathcal F_t^s)_{t\geq s}$ of the filtration
\[
 \mathcal F_t^{s,\mathrm{raw}}=
 \sigma\big(W_r-W_s,\Pi((s,r]\times A):
           s\leq r\leq t,\ A\in\mathcal E_f\big),
\]
where $\mathcal E_f$ consists of the Borel subsets of $E\times\mathbb R^+$
of finite $(m\otimes\dd\theta)$-measure. We denote by $\mathcal U_s$
the set of all $\mathbb F^s$-predictable $U$-valued controls on
$[s,T]$ and by $\mathcal T^s_{[s,T]}$ the set of all $[s,T]$-valued
$\mathbb F^s$-stopping times. Controls are identified
$\dd t\otimes\mathbb P$-a.e.\ and stopping times a.s.
In particular, the admissible pairs do not depend on $(x,\lambda)$.

\begin{samepage}
\begin{assumption}\label{ass:diffusion}
The functions $g$ and $\sigma$ are continuous on $[0,T]\times
\mathbb R^n\times U$ with values in $\mathbb R^n$ and
$\mathbb R^{n\times d}$, respectively. There exists a constant
$C>0$ such that for all $t\in[0,T]$, $x,x'\in\mathbb R^n$ and
$u\in U$,
\begin{equation}\label{eq:diffusion-bounds}
 |g(t,x,u)-g(t,x',u)|+\|\sigma(t,x,u)-\sigma(t,x',u)\|_{\mathrm{HS}}
 \leq C|x-x'|.
\end{equation}
\end{assumption}
\end{samepage}

By Assumption~\ref{ass:diffusion} and the compactness of $U$, we have
$|g(t,x,u)|+\|\sigma(t,x,u)\|_{\mathrm{HS}}\leq C(1+|x|)$.

\begin{assumption}\label{ass:jumps}
The function $\gamma:[0,T]\times\mathbb R^n\times U\times E\to\mathbb R^n$
is Borel measurable. For $m$-almost every $z\in E$, the map
$(t,x,u)\mapsto\gamma(t,x,u,z)$ is continuous.
\end{assumption}

Redefining $\gamma$ on an $m$-null set of marks, we may assume
this continuity for every $z\in E$.

\begin{remark}
Note that under Assumption~\ref{ass:jumps}, we require neither
Lipschitz continuity nor linear growth of $\gamma$ in $x$.
For instance, we may take
\[
 \gamma\Bigl(t,x,u,z\Bigr)=z\,\psi(t,u)\big(\sqrt{|x|}+e^{x^2}\big),\qquad
 n=1,\quad E=\mathbb R,\quad \psi\in C([0,T]\times U).
\]
For $z\,\psi(t,u)\ne0$ this function fails to be locally Lipschitz
at zero and grows faster than any polynomial at infinity.
Pham~\cite[(2.3)--(2.4)]{Pham1998} uses a square-integrable
bound in the mark, and Shao and Tian~\cite{ShaoTian2021} impose
a mean-square Lipschitz condition. Li, Wang and
Xi~\cite[Assumption~2.6(ii)]{LiWangXi} allow a nonintegrable
envelope but retain Lipschitz and linear growth bounds for almost
every mark.
\end{remark}

It follows from Li, Wang and Xi~\cite[Proposition~2.1]{LiWangXi}
that the system \eqref{eq:hawkes}--\eqref{eq:hawkes-intensity}
admits a pathwise unique nonexplosive strong solution and that $N$
has compensator $\Lambda_{t-}m(\dd z)\,\dd t$.
Solving \eqref{eq:hawkes-intensity}, we obtain
\begin{equation}\label{eq:intensity-positive}
 \Lambda_t=\lambda e^{-\alpha(t-s)}+\lambda_\infty\bigl(1-e^{-\alpha(t-s)}\bigr)
 +\beta\int_{(s,t]}e^{-\alpha(t-r)}\,\dd N_r
 \geq\lambda e^{-\alpha(t-s)} .
\end{equation}
Moreover, for each $p\geq1$ and $\bar\beta>0$,
\begin{equation}\label{eq:os-intensity-moments}
 \mathbb E N_T^p+\mathbb E\sup_{s\leq t\leq T}\Lambda_t^p
 +\mathbb E\left(\int_s^T\Lambda_r\,\dd r\right)^p
 \leq C_{p,T,\bar\beta}(1+\lambda^p),\qquad 0\leq\beta\leq\bar\beta.
\end{equation}
For the uniformity in $\beta$, let $\lambda_1\leq\lambda_2$ and
$\beta_1\leq\beta_2$. Thinning the same $\Pi$ in \eqref{eq:hawkes},
we see by induction over the arrivals that
$\Lambda^{(1)}_t\leq\Lambda^{(2)}_t$ for $s\leq t\leq T$ and
$N^{(1)}\leq N^{(2)}$ as measures.
It thus suffices to use the moment estimate at $\bar\beta$.

Under Assumptions~\ref{ass:diffusion} and~\ref{ass:jumps},
\eqref{eq:state} admits a pathwise unique c\`adl\`ag strong solution
for each $u\in\mathcal U_s$. Indeed, as in the proof of Li, Wang and Xi~\cite[Proposition~2.7]{LiWangXi}, we solve the diffusion equation
between successive arrivals~\cite{IkedaWatanabe1989}.
At $S_j=\inf\{t\in(s,T]:N_t\geq j\}$, with $\inf\varnothing=\infty$,
the new initial value is
\[
 X^u_{S_j}=X^u_{S_j-}+\gamma\bigl(S_j,X^u_{S_j-},u_{S_j},\Xi_j\bigr),
 \qquad 1\leq j\leq N_T,
\]
where $\Xi_j$ is the mark at $S_j$. As $X^u_{S_j}$ need not be
integrable, we restart on $\bigl\{S_j\leq T,\ |X^u_{S_j}|\leq k\bigr\}$ and
use pathwise uniqueness as $k\uparrow\infty$. By compensation,
predictable representatives of the same control agree at every
arrival a.s.

\begin{assumption}\label{ass:rewards}
The running reward $f$ and the stopping reward $h$ are bounded
and continuous on $[0,T]\times\mathbb R^n\times\mathbb R^+\times U$
and $\mathbb R^n\times\mathbb R^+$, respectively.
\end{assumption}

For a given control $u\in\mathcal U_s$ and stopping time
$\tau\in\mathcal T^s_{[s,T]}$, the expected discounted reward is
\[
 J(s,x,\lambda;u,\tau)
 =\mathbb E\bigg[\int_s^\tau e^{-c(r-s)}
 f(r,X_r^u,\Lambda_r,u_r)\,\dd r+e^{-c(\tau-s)}h(X_\tau^u,\Lambda_\tau)\bigg],
\]
where $c\geq0$ is the discount rate. Maximizing over the control
and the stopping time, we obtain the value function
\begin{equation}\label{eq:value}
 V(s,x,\lambda)=\sup_{u\in\mathcal U_s,\,\tau\in\mathcal T^s_{[s,T]}}
                   J(s,x,\lambda;u,\tau).
\end{equation}

\begin{remark}\label{rem:arrival-information}
Since the control process is predictable, the action $u_{S_j}$ at
the $j$th arrival is determined by the information available just
before $S_j$. On $\{\tau=S_j\}$, however, the stopping reward is
\[
 h(X_\tau^u,\Lambda_\tau)
 =h\big(X_{\tau-}^u+\gamma(\tau,X_{\tau-}^u,u_\tau,\Xi_j),
                                      \Lambda_{\tau-}+\beta\big),
\]
so the decision to stop may take account of both the jump in $X^u$
and the increase in intensity.
\end{remark}

Taking $\tau=s$ in \eqref{eq:value}, we get $V\geq h$, with equality
at $T$. Moreover, as $c\geq0$,
\begin{equation}\label{eq:elementary-value-bounds}
 |V(s,x,\lambda)|\leq\sup_{u,\tau}|J(s,x,\lambda;u,\tau)|
 \leq(T-s)\|f\|_\infty+\|h\|_\infty\leq C_{f,h},
\end{equation}
where $C_{f,h}=T\|f\|_\infty+\|h\|_\infty$.

For Borel sets $E_M\uparrow E$, let $X^{M,u},J^M,V^M$ correspond
to $\gamma^M=\gamma\mathbf1_{E_M}$ in \eqref{eq:state}, keeping
all arrivals in \eqref{eq:hawkes}. Since $X^{M,u}=X^u$ on
$\{N((s,T]\times E_M^c)=0\}$, we deduce from
\eqref{eq:elementary-value-bounds} and \eqref{eq:os-intensity-moments} that
\begin{equation}\label{eq:os-truncation}
\begin{aligned}
 |V^M-V|(s,x,\lambda)
 &\leq\sup_{u,\tau}|J^M-J|(s,x,\lambda;u,\tau)\\
 &\leq 2C_{f,h}\,\mathbb P\big(N((s,T]\times E_M^c)>0\big)\\
 &\leq 2C_{f,h}\,m(E_M^c)\,\mathbb E\int_s^T\Lambda_r\,\dd r
 \leq C(1+\lambda)m(E_M^c).
\end{aligned}
\end{equation}

As in Bensoussan and
Chevalier-Roignant~\cite[Section~4]{BensoussanChevalierRoignant2024},
each arrival updates both coordinates according to
\begin{equation}\label{eq:jump-map}
 \Gamma(t,x,\lambda,u,z)=\bigl(x+\gamma(t,x,u,z),\lambda+\beta\bigr).
\end{equation}
For $u\in U$, the local part of the generator is
\[
\begin{aligned}
 \mathcal A^u\phi(t,x,\lambda)
 &=g(t,x,u)\cdot D_x\phi(t,x,\lambda)
  +\alpha(\lambda_\infty-\lambda)\partial_\lambda\phi(t,x,\lambda)\\
 &\quad+\tfrac12\operatorname{tr}\Bigl[\bigl(\sigma\sigma^\top\bigr)(t,x,u)
                              D^2_{xx}\phi(t,x,\lambda)\Bigr],
\end{aligned}
\]
where $D_x\phi$ and $D^2_{xx}\phi$ denote the gradient and Hessian
of $\phi$ with respect to $x$. The jump operator is given by
\begin{equation}\label{eq:operators}
 \mathcal I^u q(t,x,\lambda)
 =\lambda\int_E\Bigl[q\bigl(t,\Gamma(t,x,\lambda,u,z)\bigr)-q(t,x,\lambda)\Bigr]m(\dd z).
\end{equation}
Here $q$ need only be Borel measurable with absolutely integrable
jump increments. Whenever both terms are defined we write
$\mathcal L^u\phi=\mathcal A^u\phi+\mathcal I^u\phi$.
If $q$ is bounded, then $|\mathcal I^u q|\leq2\lambda\|q\|_\infty$.
If, in addition, $q$ is continuous, we deduce from
Assumption~\ref{ass:jumps} and dominated convergence that
$\mathcal I^u q$ is continuous in $(t,x,\lambda,u)$.

In Sections~\ref{sec:characterization} and~\ref{sec:comparison}
we shall show that $V$ is the unique bounded continuous viscosity
solution of the obstacle problem
\begin{equation}\label{eq:obstacle}
\begin{cases}
 \displaystyle\min\left\{v-h,\,
 -\partial_t v+cv-\sup_{u\in U}\big[\mathcal L^u v+f(\cdot,u)\big]\right\}=0,
 & (t,x,\lambda)\in(0,T)\times\mathbb R^n\times\mathbb R^+,\\[3pt]
 v(T,x,\lambda)=h(x,\lambda), & (x,\lambda)\in\mathbb R^n\times\mathbb R^+ .
\end{cases}
\end{equation}
Here and below we regard $h$ as constant in time.
For open $D\subset(0,T)\times\mathbb R^n\times\mathbb R^+$,
$C^{1,2}(D)$ consists of the functions in $C(D)$ with continuous
first derivative in time and continuous first and second partial
derivatives in $(x,\lambda)$. On an open Euclidean domain $D$,
$C^k(D)$ denotes the functions with continuous derivatives through
order $k$, and $C^\infty(D)=\bigcap_{k\geq1}C^k(D)$.

\begin{definition}\label{def:viscosity}
A bounded upper semicontinuous function $v$ on
$[0,T]\times\mathbb R^n\times\mathbb R^+$ is a viscosity subsolution
of \eqref{eq:obstacle} if $v(T,\cdot)\leq h$ and
\[
\begin{aligned}
 \min\bigg\{&v(t,x,\lambda)-h(x,\lambda),\,
       -\partial_t\phi(t,x,\lambda)+cv(t,x,\lambda)\\
 &-\sup_{u\in U}\big[
       \mathcal A^u\phi(t,x,\lambda)
       +\mathcal I^u v(t,x,\lambda)+f(t,x,\lambda,u)\big]\bigg\}\leq0
\end{aligned}
\]
whenever $v-\phi$ has a local maximum of zero at an interior point
$(t,x,\lambda)$, with $\phi$ of class $C^{1,2}$ in a neighborhood
of that point. A bounded lower semicontinuous function $v$ is a
viscosity supersolution if $v(T,\cdot)\geq h$ and the reverse
inequality holds whenever $v-\phi$ has a local minimum of zero at
an interior point. A viscosity solution is both a subsolution and a
supersolution.
\end{definition}

In the nonlocal formulation of Barles and
Imbert~\cite[Definition~2]{BarlesImbert2008}, the test function and
the candidate solution enter different parts of the integral.
Here $m(E)=1$ and $v$ is bounded, so we may use $v$ throughout
the integral. No extension of $\phi$ beyond the neighborhood of
contact is needed. We prescribe no boundary condition at $\lambda=0$.

We shall use the following function to localize both the controlled
paths and the extrema in the comparison argument.

\begin{lemma}
\label{lem:slow-growth}
Under Assumption~\ref{ass:jumps}, there exist nonnegative
functions $F\in C^\infty(\mathbb R^n)$ and
$\varrho\in L^1(E,m)$ such that $F(x)\to\infty$ as $|x|\to\infty$,
\begin{equation}
 (1+|x|)|D F(x)|+(1+|x|)^2\|D^2 F(x)\|_{\mathrm{op}}\leq C,
 \label{eq:slow-properties}
\end{equation}
and, outside a single $m$-null set,
\begin{equation}
 -F(x)\leq F(x+\gamma(t,x,u,z))-F(x)\leq \varrho(z)
 \quad\text{for all }(t,x,u).
 \label{eq:slow-increment}
\end{equation}
\end{lemma}

\begin{proof}
The idea is to let $F$ increase by one on each of a sequence
of disjoint annuli. Starting with $R_0=1$, choose $R_{j+1}\geq2R_j$ so that
$m(E_j^*)\leq2^{-j-1}$, where
\begin{equation}\label{eq:slow-tail-sets}
 E_j^*=\left\{z\in E:\sup_{t\in[0,T],\,|x|\leq R_j,\,u\in U}
             |x+\gamma(t,x,u,z)|>R_{j+1}\right\}.
\end{equation}
This is possible by Assumption~\ref{ass:jumps}, since the supremum
over the compact set is finite and may be taken over a countable
dense subset. Put
\[
 F(x)=\sum_{j\geq0}\psi_0(|x|/R_j),
\]
where $\psi_0:[0,\infty)\to[0,1]$ is smooth and nondecreasing,
$\psi_0=0$ on $[0,1]$ and $\psi_0=1$ on $[2,\infty)$. The sum is
locally finite and $F(x)\geq j+1$ for $|x|\geq2R_j$. Since only the
$j$th summand varies on $R_j<|x|<2R_j$ and these annuli are
disjoint, \eqref{eq:slow-properties} follows by scaling.

To verify \eqref{eq:slow-increment}, let $j=\min\{i\geq0:|x|\leq R_i\}$.
Then $F(x)\geq j-1$. For $k\geq j+1$ we have $|x|\leq R_{k-1}$,
so the $k$th summand of $F(x+\gamma(t,x,u,z))$ can be positive
only if $z\in E_{k-1}^*$, by \eqref{eq:slow-tail-sets}. Hence
\[
\begin{aligned}
 F(x+\gamma(t,x,u,z))-F(x)
 &\leq \sum_{k=0}^{j}\psi_0\left(\frac{|x+\gamma(t,x,u,z)|}{R_k}\right)
     +\sum_{k\geq j+1}\mathbf1_{E_{k-1}^*}(z)-(j-1)\\
 &\leq 2+\sum_{k\geq j}\mathbf1_{E_k^*}(z)\leq\varrho(z),
\end{aligned}
\]
where $\varrho(z)=2+\sum_{k\geq0}\mathbf1_{E_k^*}(z)$. By construction,
\begin{equation}\label{eq:slow-envelope-bound}
 \int_E\varrho(z)m(\dd z)=2+\sum_{j\geq0}m(E_j^*)
 \leq2+\sum_{j\geq0}2^{-j-1}=3 .
\end{equation}
This proves \eqref{eq:slow-increment} since $F\geq0$.
\end{proof}

\section{Dynamic programming and viscosity characterization}
\label{sec:characterization}

In this section we establish the DPP under
Assumptions~\ref{ass:diffusion}--\ref{ass:rewards} and show that $V$
is a viscosity solution of \eqref{eq:obstacle}. We first couple two
systems with different initial data. The resulting estimate holds
simultaneously at all stopping times, including arrival times.

\subsection{Continuity of the value function}

To use the same controls and stopping times for all $s$, we work
in elapsed time. On a copy
$(\Omega^0,\mathcal F^0,\mathbb P^0)$ of the canonical space of
Section~\ref{sec:problem}, let $(B,\Pi^0)$ be the coordinate noises
and $\mathbb G^0=(\mathcal G_r^0)_{r\geq0}$ the usual augmentation
of their raw filtration $(\mathcal G_r^{0,\mathrm{raw}})_{r\geq0}$.
We denote by $\mathcal U^0$ the class of $\mathbb G^0$-predictable
$U$-valued controls on $[0,T]$ and by $\mathcal T^0$ the class of
$\mathbb G^0$-stopping times with values in $[0,T]$.

For $u^0\in\mathcal U^0$, the discounted reward from stopping after
$r$ units of time, or at maturity if it comes first, is
\begin{equation}\label{eq:os-elapsed-cost}
\begin{aligned}
 \mathcal R_r(s,x,\lambda;u^0)
 &=\int_0^{r\wedge H_s}e^{-c\ell}
     f(s+\ell,Z_\ell,L_\ell^\lambda,u^0_\ell)\,\dd\ell\\
 &\quad+e^{-c(r\wedge H_s)}
   h\bigl(Z_{r\wedge H_s},L_{r\wedge H_s}^\lambda\bigr),\qquad 0\leq r\leq T,
\end{aligned}
\end{equation}
where $H_s=T-s$. Here $(Z,L^\lambda)$, with $Z=Z^{s,x,\lambda}$,
solves \eqref{eq:hawkes}--\eqref{eq:state} on $[0,T]$ from $(x,\lambda)$
at time zero under $u^0$, driven by $(B,\Pi^0)$ with coefficients
evaluated at $(s+r)\wedge T$. For $\vartheta\in\mathcal T^0$ we write
\[
 \mathcal J(s,x,\lambda;u^0,\vartheta)
 =\mathbb E^0\mathcal R_\vartheta(s,x,\lambda;u^0),
\]
where $\mathbb E^0$ denotes expectation under $\mathbb P^0$.

For deterministic $t\geq s$, consider the increment map
$\Theta_t:\Omega\to\Omega^0$ given by
\[
 B_r\circ\Theta_t=W_{t+r}-W_t,\qquad
 \Pi^0((0,r]\times A)\circ\Theta_t=\Pi((t,t+r]\times A),
 \qquad r\geq0,
\]
where $A\in\mathcal E_f$. By stationary independent increments,
$\Theta_t$ has law $\mathbb P^0$ and is independent of $\mathcal F_t^s$.
Here and below the augmented and raw $\sigma$-fields at each
deterministic time agree modulo null sets. Indeed, for a bounded
continuous function $\Psi$ of finitely many Brownian increments
and Poisson counts of finite intensity after $s$,
\[
 \mathbb E[\Psi\mid\mathcal F_{t+\delta}^{s,\mathrm{raw}}]
 \longrightarrow\mathbb E[\Psi\mid\mathcal F_t^{s,\mathrm{raw}}]
 \quad\text{in }L^1(\mathbb P)\quad\text{as }\delta\downarrow0.
\]
To see this, omit the increments on $(t,t+\delta]$. The two conditional
expectations then agree and the error tends to zero by dominated
convergence. The assertion follows by density and the reverse
martingale convergence theorem.

Since $\mathcal F_{s+r}^{s,\mathrm{raw}}=
\Theta_s^{-1}(\mathcal G_r^{0,\mathrm{raw}})$, each admissible pair
in \eqref{eq:value} admits the representation
\[
 u_{s+r}=u_r^0\circ\Theta_s\quad\dd r\otimes\mathbb P\text{-a.e. on }[0,H_s]\times\Omega,
 \qquad \tau=s+(\vartheta\wedge H_s)\circ\Theta_s\quad\text{a.s.},
\]
where $(u^0,\vartheta)\in\mathcal U^0\times\mathcal T^0$.
For controls this follows by considering predictable rectangles,
using a raw predictable version and extending it by a fixed action
after $H_s$. For each rational $\ell\in(0,H_s)$ choose
$A_\ell\in\mathcal G_\ell^{0,\mathrm{raw}}$ such that
$\Theta_s^{-1}A_\ell=\{\tau-s<\ell\}$ modulo null sets. Then
\[
 \vartheta(\omega^0)=\inf\big(\{\ell\in\mathbb Q\cap(0,H_s):\omega^0\in A_\ell\}
                           \cup\{H_s\}\big)
\]
has the required property. Its strict sublevel events are raw
and $\vartheta\in\mathcal T^0$ by right continuity. The same argument
gives such a version for every $\vartheta\in\mathcal T^0$.
Conversely, each elapsed pair gives an admissible pair by the above shift.

The shift preserves the jump sums and, by localization and the
It\^o isometry, the Brownian integrals. Thus by pathwise uniqueness,
\[
 (X_{s+r}^u,\Lambda_{s+r})=\bigl(Z_r,L_r^\lambda\bigr)\circ\Theta_s
 \quad\text{for all }0\leq r\leq H_s\quad\text{a.s.}
\]
Hence $J(s,x,\lambda;u,\tau)=\mathcal J(s,x,\lambda;u^0,\vartheta)$ and
\begin{equation}
 V(s,x,\lambda)=\sup_{(u^0,\vartheta)\in\mathcal U^0\times\mathcal T^0}
                      \mathcal J(s,x,\lambda;u^0,\vartheta).
 \label{eq:os-elapsed-value}
\end{equation}

For a fixed $u^0\in\mathcal U^0$, we couple
$(Z,L^\lambda)$ and $(\widetilde Z,L^\mu)$ by using
the same Brownian motion $B$ and thinning the same
Poisson random measure $\Pi^0$, where $Z=Z^{s,x,\lambda}$
and $\widetilde Z=Z^{s',x',\mu}$.
Stopping each path at its own horizon, we put
\[
 d_\infty(u^0)=\sup_{0\leq r\leq T}
 \big|\bigl(Z_{r\wedge H_s},L^\lambda_{r\wedge H_s}\bigr)
      -\bigl(\widetilde Z_{r\wedge H_{s'}},L^\mu_{r\wedge H_{s'}}\bigr)\big|.
\]

The mean-square estimate used by Shao and Tian~\cite{ShaoTian2021}
need not hold here. Indeed, for the intensity alone,
\[
 \int_0^\infty
 |\beta\mathbf1_{\{\theta\leq\lambda\}}
      -\beta\mathbf1_{\{\theta\leq\mu\}}|^2\,\dd\theta
 =\beta^2|\lambda-\mu|,
\]
so the coefficient is only $1/2$-H\"older in
$L^2((0,\infty),\dd\theta)$ for $\beta>0$. Moreover, the jump
amplitude need not have any finite moment. For estimates with
truncated amplitudes, see Li, Wang and Xi~\cite[Proposition~3.5 and Lemma~3.7]{LiWangXi}.
We shall compare the paths in probability.

\begin{lemma}
\label{lem:elapsed-stability}
Under Assumptions~\ref{ass:diffusion} and~\ref{ass:jumps}, let
$K\subset[0,T]\times\mathbb R^n\times\mathbb R^+$ be compact. For each $\eta>0$ there is a
compact set $K_\eta\subset \mathbb R^n\times\mathbb R^+$ such that
\begin{equation}
 \sup_{\substack{(s,x,\lambda)\in K\\u^0\in\mathcal U^0}}
 \mathbb P^0\Bigl(\bigl(Z_r,L_r^\lambda\bigr)\notin K_\eta
                    \text{ for some }r\in[0,T]\Bigr)\leq\eta.
 \label{eq:elapsed-compact}
\end{equation}
Moreover, for every $\varepsilon>0$,
\begin{equation}
 \lim_{\delta\downarrow0}
 \sup_{\substack{(s,x,\lambda),(s',x',\mu)\in K,\,u^0\in\mathcal U^0\\
                 |s-s'|+|x-x'|+|\lambda-\mu|\leq\delta}}
 \mathbb P^0\bigl(d_\infty(u^0)>\varepsilon\bigr)=0.
 \label{eq:elapsed-stable}
\end{equation}
\end{lemma}

\begin{proof}
We first confine both paths to a compact set with high probability.
Up to the first unmatched arrival, we compare the two diffusions
between successive common jumps. At each such jump it suffices to
estimate the probability of a large oscillation of the jump map.

For $F$ in Lemma~\ref{lem:slow-growth}, the continuous drift and the
Brownian integrand in It\^o's formula for $F(Z)$ are bounded by
\eqref{eq:diffusion-bounds} and \eqref{eq:slow-properties}. Denote
the Brownian integral by $M^F$. Using the uncompensated jump sum and
\eqref{eq:slow-increment}, we obtain
\begin{equation}\label{eq:segment-tight}
\begin{aligned}
 \mathbb E^0\sup_{0\leq r\leq T}F(Z_r)
 &\leq F(x)+CT+\mathbb E^0\sup_{0\leq r\leq T}|M_r^F|
 +\mathbb E^0\int_0^T L_r^\lambda\,\dd r\int_E\varrho(z)m(\dd z)\\
 &\leq F(x)+CT+2\bigl(\mathbb E^0\langle M^F\rangle_T\bigr)^{1/2}
       +3\mathbb E^0\int_0^T L_r^\lambda\,\dd r
 \leq F(x)+C(1+\lambda).
\end{aligned}
\end{equation}
Since $F(x)\to\infty$ as $|x|\to\infty$, \eqref{eq:elapsed-compact}
follows from \eqref{eq:intensity-positive} and \eqref{eq:os-intensity-moments}.

Fix $(s,x,\lambda),(s',x',\mu)\in K$ with
$|s-s'|+|x-x'|+|\lambda-\mu|\leq\delta$. Let $\zeta$ be the
first time at which just one system accepts a point of $\Pi^0$,
with $\inf\varnothing=\infty$. It follows from
Li, Wang and Xi~\cite[Lemma~2.3]{LiWangXi} that
\begin{equation}\label{eq:elapsed-mismatch}
 \mathbb P^0(\zeta\leq T)
 =1-\exp\left\{-\frac{1-e^{-\alpha T}}{\alpha}|\lambda-\mu|\right\}
 \leq\frac{1-e^{-\alpha T}}{\alpha}|\lambda-\mu|\leq T\delta .
\end{equation}
Note that for $r<\zeta$ the two systems have the same arrivals,
so that $|L^\lambda_r-L^\mu_r|=e^{-\alpha r}|\lambda-\mu|$.

Let $\bar N$ be driven by $\Pi^0$ with initial intensity
$\bar\lambda=\max_{(s,x,\lambda)\in K}\lambda$. By the ordering in
Section~\ref{sec:problem}, every arrival in either system is an
arrival of $\bar N$ with the same mark. For Borel $E'\subset E$,
compensation and \eqref{eq:os-intensity-moments} yield
\begin{equation}\label{eq:dominating-marks}
 \mathbb P^0\big(\bar N((0,T]\times E')>0\big)
 \leq m(E')\,\mathbb E^0\int_0^T L^{\bar\lambda}_r\,\dd r
 \leq C_K m(E').
\end{equation}

Denote the successive arrival times of $\bar N$ by $\bar S_j$, setting
$\bar S_0=0$ and $\bar S_j=T$ if there are fewer than $j$ arrivals by $T$.
For each fixed $j$ we claim that for every $\varepsilon>0$,
\begin{equation}\label{eq:segment-stability}
 \lim_{\delta\downarrow0}
 \sup_{\substack{(s,x,\lambda),(s',x',\mu)\in K,\,u^0\in\mathcal U^0\\
                 |s-s'|+|x-x'|+|\lambda-\mu|\leq\delta}}
 \mathbb P^0\Biggl(\sup_{0\leq r\leq \bar S_j}|Z_r-\widetilde Z_r|>\varepsilon\Biggr)=0.
\end{equation}
The claim holds for $j=0$. Suppose it holds for $j$.
From $Z_{\bar S_j}$ and $\widetilde Z_{\bar S_j}$, let $Y,Y'$ follow
the respective diffusions without jumps up to $T$, with the same
$B$ and $u^0$. By \eqref{eq:diffusion-bounds}, Doob's inequality
and Gronwall's inequality,
\begin{equation}\label{eq:segment-bounds}
 \mathbb E_{\bar S_j}^0\sup_{\bar S_j\leq r\leq T}|Y_r|^2
 \leq C\Bigl(1+|Y_{\bar S_j}|^2\Bigr),
\end{equation}
where $\mathbb E^0_{\vartheta}$ denotes conditional expectation
given $\mathcal G_\vartheta^0$.

Stopping at
$\vartheta^A=\inf\{r\in[\bar S_j,T]:|Y_r|\vee|Y'_r|\geq A\}\wedge T$,
we have, for $0\leq\ell\leq T$,
\[
\begin{aligned}
 &\mathbb E_{\bar S_j}^0\sup_{\bar S_j\leq r\leq(\bar S_j+\ell)\wedge\vartheta^A}
             |Y_r-Y'_r|^2\\
 &\leq 3|Y_{\bar S_j}-Y'_{\bar S_j}|^2+
 C\mathbb E_{\bar S_j}^0\int_{\bar S_j}^{(\bar S_j+\ell)\wedge\vartheta^A}
      \big(|Y_r-Y'_r|^2+\omega_A(\delta)^2\big)\,\dd r\\
 &\leq3|Y_{\bar S_j}-Y'_{\bar S_j}|^2+C\omega_A(\delta)^2+
 C\int_0^\ell\mathbb E_{\bar S_j}^0
 \sup_{\bar S_j\leq r\leq(\bar S_j+\ell')\wedge\vartheta^A}|Y_r-Y'_r|^2\,\dd\ell' ,
\end{aligned}
\]
where $\omega_A$ is a common modulus of continuity in time of
$g,\sigma$ on $[0,T]\times\overline B_A(0)\times U$. Indeed, the
calendar times $(s+r)\wedge T$ and $(s'+r)\wedge T$ differ by at
most $\delta$. Applying Gronwall's inequality again, we obtain
\begin{equation}\label{eq:segment-difference}
 \mathbb E_{\bar S_j}^0\sup_{\bar S_j\leq r\leq\vartheta^A}|Y_r-Y'_r|^2
 \leq C\Bigl(|Y_{\bar S_j}-Y'_{\bar S_j}|^2+\omega_A(\delta)^2\Bigr).
\end{equation}
Here we may first restrict both estimates to
$\Bigl\{|Y_{\bar S_j}|+|Y'_{\bar S_j}|\leq k\Bigr\}$ and then let $k\uparrow\infty$.

By \eqref{eq:segment-tight} and \eqref{eq:segment-bounds},
\[
 \mathbb P^0\Biggl(\sup_{\bar S_j\leq r\leq T}|Y_r|\geq A\Biggr)
 \leq \mathbb P^0\bigl(|Z_{\bar S_j}|>M\bigr)+\frac{C(1+M^2)}{A^2}
 \longrightarrow0
\]
uniformly on taking first $A\uparrow\infty$ and then $M\uparrow\infty$.
The same holds for $Y'$. For $b>0$ we infer from
\eqref{eq:segment-difference} that
\begin{equation}\label{eq:segment-tails}
\begin{aligned}
 \mathbb P^0\Biggl(\sup_{\bar S_j\leq r\leq T}|Y_r-Y'_r|>\varepsilon\Biggr)
 &\leq\mathbb P^0\Biggl(\sup_{\bar S_j\leq r\leq T}
                 (|Y_r|\vee|Y'_r|)\geq A\Biggr)+\mathbb P^0\Bigl(|Y_{\bar S_j}-Y'_{\bar S_j}|>b\Bigr)\\
 &\quad+C\varepsilon^{-2}\big(b^2+\omega_A(\delta)^2\big).
\end{aligned}
\end{equation}
In view of \eqref{eq:segment-stability}, the left-hand side tends
uniformly to zero on letting $\delta\downarrow0$, $b\downarrow0$
and $A\uparrow\infty$ in this order.

On $[\bar S_j,\bar S_{j+1})$, $Z$ and $\widetilde Z$
coincide with $Y$ and $Y'$, respectively. If both systems jump at $\bar S_{j+1}$, they use the same mark $z$ and action.
For $2\delta\leq b\leq\varepsilon$, on
$\Bigl\{|Y_{\bar S_{j+1}}|\vee|Y'_{\bar S_{j+1}}|<A,\,|Y_{\bar S_{j+1}}-Y'_{\bar S_{j+1}}|\leq b/2\Bigr\}$, their distance
after the jump is at most $b/2+\omega_A^\gamma(b,z)$, where
\[
 \omega_A^\gamma(b,z)=\sup_{\substack{t_1,t_2,x_1,x_2,u\\|t_1-t_2|+|x_1-x_2|\leq b}}
 |\gamma(t_1,x_1,u,z)-\gamma(t_2,x_2,u,z)|
\]
with $(t_i,x_i,u)\in[0,T]\times\overline B_A(0)\times U$ for $i=1,2$.
The supremum is measurable in $z$ by separability. If neither system jumps, the
distance is unchanged. Consequently,
\eqref{eq:elapsed-mismatch} and \eqref{eq:dominating-marks} give
\begin{equation}\label{eq:candidate-update}
\begin{aligned}
 &\mathbb P^0\Bigl(|Z_{\bar S_{j+1}}-\widetilde Z_{\bar S_{j+1}}|>\varepsilon\Bigr)\\
 &\leq \mathbb P^0\Bigl(|Y_{\bar S_{j+1}}|\vee|Y'_{\bar S_{j+1}}|\geq A\Bigr)
       +\mathbb P^0\Bigl(|Y_{\bar S_{j+1}}-Y'_{\bar S_{j+1}}|>b/2\Bigr)\\
 &\quad+\mathbb P^0(\zeta\leq T)
       +\mathbb P^0\Big(\bar N\big((0,T]\times
        \{z:\omega_A^\gamma(b,z)>\varepsilon/2\}\big)>0\Big)\\
 &\leq \mathbb P^0\Bigl(|Y_{\bar S_{j+1}}|\vee|Y'_{\bar S_{j+1}}|\geq A\Bigr)
       +\mathbb P^0\Bigl(|Y_{\bar S_{j+1}}-Y'_{\bar S_{j+1}}|>b/2\Bigr)\\
 &\quad+T\delta+C_K m\{z:\omega_A^\gamma(b,z)>\varepsilon/2\}.
\end{aligned}
\end{equation}
For fixed $b$, the second probability in \eqref{eq:candidate-update}
tends uniformly to zero by \eqref{eq:segment-tails}. By
Assumption~\ref{ass:jumps} and bounded convergence,
\[
 \lim_{b\downarrow0}m\{z:\omega_A^\gamma(b,z)>\varepsilon/2\}
 =\int_E\lim_{b\downarrow0}\mathbf1_{\{\omega_A^\gamma(b,z)>\varepsilon/2\}}\,m(\dd z)=0.
\]
Thus no integrability of $\omega_A^\gamma(b,\cdot)$ is needed.
Letting $\delta\downarrow0$, $b\downarrow0$ and finally $A\uparrow\infty$
in \eqref{eq:candidate-update}, we obtain \eqref{eq:segment-stability}
at $\bar S_{j+1}$.

Since $\mathbb P^0(\bar S_j<T)\leq\mathbb E^0\bar N((0,T]\times E)/j
\leq C_K/j$, the estimates extend to $[0,T]$. Moreover, on $\{\zeta>T\}$ the intensities differ by at most
$|\lambda-\mu|$. In view of \eqref{eq:elapsed-mismatch}, we have
\begin{equation}\label{eq:common-interval}
 \lim_{\delta\downarrow0}
 \sup_{\substack{(s,x,\lambda),(s',x',\mu)\in K,\,u^0\in\mathcal U^0\\
                 |s-s'|+|x-x'|+|\lambda-\mu|\leq\delta}}
 \mathbb P^0\Biggl(\sup_{0\leq r\leq T}
 |(Z_r,L_r^\lambda)-(\widetilde Z_r,L_r^\mu)|>\varepsilon\Biggr)=0 .
\end{equation}

Suppose now that $s\leq s'$. Since $H_{s'}\leq H_s$,
\[
 d_\infty(u^0)\leq\sup_{0\leq r\leq H_{s'}}
   |(Z_r,L_r^\lambda)-(\widetilde Z_r,L_r^\mu)|
+\sup_{H_{s'}\leq r\leq H_s}
   |(Z_r,L_r^\lambda)-(Z_{H_{s'}},L_{H_{s'}}^\lambda)|.
\]
The first term is covered by \eqref{eq:common-interval}. For the
second, note that $H_s-H_{s'}=s'-s\leq\delta$.
Let $Y$ evolve without jumps from $Z_{H_{s'}}$ at time $H_{s'}$. From
Doob's inequality and \eqref{eq:segment-bounds} we derive
\[
 \mathbb E_{H_{s'}}^0\sup_{H_{s'}\leq r\leq H_s}|Y_r-Z_{H_{s'}}|^2
 \leq C(1+\delta)\mathbb E_{H_{s'}}^0\int_{H_{s'}}^{H_s}(1+|Y_r|^2)\,\dd r
 \leq C\delta\bigl(1+|Z_{H_{s'}}|^2\bigr).
\]
In the absence of an arrival on $(H_{s'},H_s]$, we have $Z=Y$ there
and $|L_r^\lambda-L_{H_{s'}}^\lambda|\leq\alpha\delta\bigl(\lambda_\infty+L_{H_{s'}}^\lambda\bigr)$.
Consequently, for fixed $M$ and sufficiently small $\delta$,
we deduce from \eqref{eq:os-intensity-moments} that
\begin{equation}\label{eq:short-horizon}
\begin{aligned}
 &\mathbb P^0\Biggl(\sup_{H_{s'}\leq r\leq H_s}
 |(Z_r,L_r^\lambda)-(Z_{H_{s'}},L_{H_{s'}}^\lambda)|>\varepsilon\Biggr)\\
 &\leq\mathbb P^0\Bigl(|Z_{H_{s'}}|\vee L_{H_{s'}}^\lambda>M\Bigr)
   +\mathbb E^0\int_{H_{s'}}^{H_s} L_r^\lambda\,\dd r
   +C\varepsilon^{-2}\delta(1+M^2)\\
 &\leq\mathbb P^0\Bigl(|Z_{H_{s'}}|\vee L_{H_{s'}}^\lambda>M\Bigr)
   +C_K\delta+C\varepsilon^{-2}\delta(1+M^2).
\end{aligned}
\end{equation}
Applying \eqref{eq:common-interval} and \eqref{eq:short-horizon}
with $\varepsilon/2$ in place of $\varepsilon$, we let first
$\delta\downarrow0$ and then $M\uparrow\infty$. In view of
\eqref{eq:elapsed-compact}, this proves \eqref{eq:elapsed-stable}.
\end{proof}

\begin{proposition}
\label{prop:os-continuity}
Under Assumptions~\ref{ass:diffusion}--\ref{ass:rewards}, for every
compact $K\subset[0,T]\times\mathbb R^n\times\mathbb R^+$,
\begin{equation}\label{eq:os-reward-continuity}
 \lim_{\delta\downarrow0}
 \sup_{\substack{(s,x,\lambda),(s',x',\mu)\in K,\,u^0\in\mathcal U^0\\
                 |s-s'|+|x-x'|+|\lambda-\mu|\leq\delta}}
 \mathbb E^0\sup_{0\leq r\leq T}
 \big|\mathcal R_r(s,x,\lambda;u^0)-\mathcal R_r(s',x',\mu;u^0)\big|=0 .
\end{equation}
Consequently, $\mathcal J$ is continuous in the initial data uniformly
over $\mathcal U^0\times\mathcal T^0$, and
$V\in C_b([0,T]\times\mathbb R^n\times\mathbb R^+)$.
\end{proposition}

\begin{proof}
Let $K_\eta$ be as in \eqref{eq:elapsed-compact} and let
$\omega_{K_\eta}$ be a common modulus of continuity of $f$ on
$[0,T]\times K_\eta\times U$ and of $h$ on $K_\eta$. Suppose
$|s-s'|+|x-x'|+|\lambda-\mu|\leq\delta$. On the event that both
paths stay in $K_\eta$ and $d_\infty(u^0)\leq\varepsilon$, we use
$|(r\wedge H_s)-(r\wedge H_{s'})|\leq\delta$ in \eqref{eq:os-elapsed-cost}.
On the complement each reward is bounded by $C_{f,h}$. It follows that
\[
\begin{aligned}
 &\mathbb E^0\sup_{0\leq r\leq T}
   \big|\mathcal R_r(s,x,\lambda;u^0)-\mathcal R_r(s',x',\mu;u^0)\big|\\
 &\leq T\omega_{K_\eta}(\delta+\varepsilon)+\|f\|_\infty\delta
        +\omega_{K_\eta}(\varepsilon)+c\|h\|_\infty\delta
        +2C_{f,h}\big[2\eta+\mathbb P^0(d_\infty(u^0)>\varepsilon)\big].
\end{aligned}
\]
By \eqref{eq:elapsed-stable}, letting $\delta\downarrow0$,
$\varepsilon\downarrow0$ and $\eta\downarrow0$ successively yields
\eqref{eq:os-reward-continuity}. The remaining assertions follow
from \eqref{eq:os-elapsed-value} and
\[
\begin{aligned}
 |V(s,x,\lambda)-V(s',x',\mu)|
 &\leq\sup_{u^0,\vartheta}\big|\mathcal J(s,x,\lambda;u^0,\vartheta)
                 -\mathcal J(s',x',\mu;u^0,\vartheta)\big|\\
 &\leq\sup_{u^0}\mathbb E^0\sup_{0\leq r\leq T}
   \big|\mathcal R_r(s,x,\lambda;u^0)-\mathcal R_r(s',x',\mu;u^0)\big| .
\end{aligned}
\]
\end{proof}

We record a consequence of the coupling for later use. Write $J^\beta$
and $V^\beta$ when the excitation parameter varies. If $f,h$ are
uniformly Lipschitz in $\lambda$, then for $0\leq\beta_1\leq\beta_2\leq\bar\beta$,
\begin{equation}\label{eq:general-excitation}
 \sup_{u,\tau}|J^{\beta_1}-J^{\beta_2}|(s,x,\lambda;u,\tau)
 \leq C_{\bar\beta}(1+\lambda)(T-s)(\beta_2-\beta_1).
\end{equation}
Indeed, up to the first arrival $\zeta$ accepted only under $\beta_2$,
\eqref{eq:intensity-positive} gives
$0\leq\Lambda^{(2)}_{r-}-\Lambda^{(1)}_{r-}
\leq(\beta_2-\beta_1)N^{(1)}_{r-}$ for $s<r\leq T\wedge\zeta$.
By compensation,
\[
 \mathbb P(\zeta\leq T)
 =\mathbb E\int_s^{T\wedge\zeta}
       \bigl(\Lambda^{(2)}_{r-}-\Lambda^{(1)}_{r-}\bigr)\,\dd r
 \leq(\beta_2-\beta_1)(T-s)\mathbb E N_T^{(1)}.
\]
On $\{\zeta>T\}$ the paths of $X^u$ coincide and
$\sup_{s\leq r\leq T}|\Lambda^{(2)}_r-\Lambda^{(1)}_r|
\leq(\beta_2-\beta_1)N_T^{(1)}$. Using boundedness of
the rewards on the complement, we obtain
\[
\begin{aligned}
 |J^{\beta_1}-J^{\beta_2}|
 &\leq C(\beta_2-\beta_1)\mathbb E N_T^{(1)}
            +2C_{f,h}\mathbb P(\zeta\leq T)\\
 &\leq C(\beta_2-\beta_1)\mathbb E\int_s^T\Lambda^{(1)}_r\,\dd r
 \leq C_{\bar\beta}(1+\lambda)(T-s)(\beta_2-\beta_1),
\end{aligned}
\]
where the last inequality follows from \eqref{eq:os-intensity-moments}.
Taking $\beta_1=0$ in \eqref{eq:general-excitation} gives
$|V^\beta-V^0|(s,x,\lambda)\leq C_{\bar\beta}(1+\lambda)(T-s)\beta$
for $0\leq\beta\leq\bar\beta$. Here $V^0$ corresponds to a Poisson
random measure with deterministic intensity. For a related limit
in a stochastic growth model, see Sakhanda and
Ricalde-Guerrero~\cite{SakhandaRicaldeGuerrero2026}.

\subsection{The dynamic programming principle}

In a Brownian filtration, De Angelis and
Milazzo~\cite[proof of Theorem~4.5]{DeAngelisMilazzo2023} use the
predictability of stopping times. Here one may stop at a totally
inaccessible arrival. As in Goldys and Wu~\mbox{\cite[Section~4]{GoldysWu2016}},
we first establish a supermartingale property and then apply optional
sampling. To this end, we paste both controls and stopping rules at
deterministic times.

Fix $t\in[s,T]$. By independence of increments,
\begin{equation}\label{eq:noise-section}
 \mathbb E[\Psi\mid\mathcal F_t^s](\omega)
 =\int_{\Omega^0}\Psi(\omega\otimes_t\omega^0)\,\mathbb P^0(\dd\omega^0)
 \quad\text{for }\mathbb P\text{-almost every }\omega,
\end{equation}
for any bounded or nonnegative $\mathcal F_T^{s,\mathrm{raw}}$-measurable
random variable $\Psi$. Here
$\omega\otimes_t\omega^0$ agrees with $\omega$ through $t$ and
has increments $\Theta_t(\omega\otimes_t\omega^0)=\omega^0$
thereafter. For a raw predictable version of $u$, put
\[
 u_\ell^{0,t,\omega}=u_{t+\ell}(\omega\otimes_t\cdot),
 \qquad 0<\ell\leq H_t=T-t,
\]
with a fixed action elsewhere. Considering predictable rectangles,
we see that $u^{0,t,\omega}\in\mathcal U^0$.

Since we may stop at a jump, we shall identify the whole path
after $t$. Take a raw measurable version of $(X^u,\Lambda)$ in
the standard Borel space $D([s,T];\mathbb R^n\times\mathbb R^+)$
of c\`adl\`ag paths. By \eqref{eq:noise-section}, raw null sets have
null sections for almost every history. Applying this observation
to raw adapted versions at a countable dense set of times including
$t,T$, we obtain an adapted section on $[0,H_t]$ by right continuity.

The drift and jump integrals split pathwise. For the Brownian
integral we first localize at
\[
 \tau_j=\inf\left\{t'\in[t,T]:
       \int_t^{t'}\|\sigma_r^u\|_{\mathrm{HS}}^2\,\dd r\geq j\right\}\wedge T,
 \qquad j\geq1,
\]
where $\sigma_r^u$ is a raw predictable version of
$\sigma(r,X_{r-}^u,u_r)$. Applying the splitting argument in
\cite[Lemma~3.2]{Dumitrescu2016} to the square-integrable process
$\sigma_r^{u,j}=\mathbf1_{\{t<r\leq\tau_j\}}\sigma_r^u$, we have
\begin{equation}\label{eq:os-split-integral}
 \left(\int_t^{t+\ell}\sigma_r^{u,j}\,\dd W_r\right)(\omega\otimes_t\cdot)
 =\int_0^\ell\sigma_{t+r}^{u,j}(\omega\otimes_t\cdot)\,\dd B_r,
 \qquad 0\leq \ell\leq H_t,
\end{equation}
$\mathbb P^0$-a.s.\ for almost every history, simultaneously for
all $j$ and $\ell$ by continuity. By \eqref{eq:diffusion-bounds}
and boundedness of c\`adl\`ag paths,
$\int_t^T\|\sigma_r^u\|_{\mathrm{HS}}^2\,\dd r<\infty$ a.s.
By \eqref{eq:noise-section} this holds on almost every section, where
$\sigma_{t+\ell}^u(\omega\otimes_t\cdot)
=\sigma\bigl(t+\ell,X^u_{(t+\ell)-}(\omega\otimes_t\cdot),u_\ell^{0,t,\omega}\bigr)$
$\dd\ell\otimes\mathbb P^0$-a.e.
Letting $j\uparrow\infty$ in \eqref{eq:os-split-integral}
and using pathwise uniqueness, we obtain
\begin{equation}\label{eq:os-restart}
 \mathbb P^0\Big(
 (X^u_{t+\ell},\Lambda_{t+\ell})(\omega\otimes_t\cdot)
    =\bigl(Z_\ell^{t,\omega},L_\ell^{\Lambda_t(\omega)}\bigr)
       \text{ for all }\ell\in[0,H_t]\Big)=1
\end{equation}
for $\mathbb P$-almost every $\omega$, where $Z^{t,\omega}$ denotes
$Z^{t,X_t^u(\omega),\Lambda_t(\omega)}$ under $u^{0,t,\omega}$.
In particular, we may take $\ell=\vartheta\wedge H_t$ in
\eqref{eq:os-restart} for any $\vartheta\in\mathcal T^0$.

\begin{lemma}\label{lem:Q-super}
For each $u\in\mathcal U_s$ the process
\begin{equation}\label{eq:Q-supermartingale}
 Q_t^u=\int_s^t e^{-c(r-s)}f(r,X_r^u,\Lambda_r,u_r)\,\dd r
       +e^{-c(t-s)}V(t,X_t^u,\Lambda_t),\qquad s\leq t\leq T,
\end{equation}
is a c\`adl\`ag supermartingale bounded in absolute value by
$C_{f,h}=T\|f\|_\infty+\|h\|_\infty$.
\end{lemma}

\begin{proof}
Fix $\varepsilon>0$ and $t\in[s,T)$. Following Bouchard and
Touzi~\cite[proof of Theorem~3.5, Step~2]{BouchardTouzi2011},
we deduce from Proposition~\ref{prop:os-continuity} and
\eqref{eq:os-elapsed-value} that the sets
\[
 \big\{(x',\mu):\mathcal J(t,x',\mu;u^0,\vartheta)
                 >V(t,x',\mu)-\varepsilon\big\},
 \qquad (u^0,\vartheta)\in\mathcal U^0\times\mathcal T^0,
\]
form an open cover of $\mathbb R^n\times\mathbb R^+$.
Choose a countable subcover indexed by $(u^{0,k},\vartheta^k)$,
$k\geq1$, taking raw predictable versions of $u^{0,k}$ and versions
of $\vartheta^k$ with raw strict sublevel sets as above. Let $A_k$
be the event that the $k$th set is the first to contain
$(X_t^u,\Lambda_t)$. Keep $\widehat u=u$ through
$t$ and, on $A_k$, put
\[
 \widehat u_r=u^{0,k}_{r-t}\circ\Theta_t,\quad t<r\leq T,
 \qquad \widehat\tau=t+(\vartheta^k\wedge H_t)\circ\Theta_t.
\]
With raw versions of $(X_t^u,\Lambda_t)$ we have
$A_k\in\mathcal F_t^{s,\mathrm{raw}}$. Thus $\widehat u$ is predictable and
\[
 \{\widehat\tau<r\}
 =\bigcup_{k\geq1}\bigl(A_k\cap\Theta_t^{-1}\{\vartheta^k<r-t\}\bigr)
 \in\mathcal F_r^{s,\mathrm{raw}},\qquad t<r\leq T.
\]
Hence $(\widehat u,\widehat\tau)$ is admissible. Since the state is
unchanged through $t$, it follows from \eqref{eq:noise-section}
and \eqref{eq:os-restart} that
\begin{equation}\label{eq:os-pasted-payoff}
\begin{aligned}
 &\mathbb E\bigg[\int_t^{\widehat\tau}e^{-c(r-t)}
 f\bigl(r,X_r^{\widehat u},\Lambda_r,\widehat u_r\bigr)\,\dd r
 +e^{-c(\widehat\tau-t)}h\bigl(X_{\widehat\tau}^{\widehat u},\Lambda_{\widehat\tau}\bigr)
                 \,\bigg|\,\mathcal F_t^s\bigg]\\
 &=\sum_{k\geq1}\mathbf1_{A_k}
             \mathcal J(t,X_t^u,\Lambda_t;u^{0,k},\vartheta^k)
 \geq V(t,X_t^u,\Lambda_t)-\varepsilon .
\end{aligned}
\end{equation}
Combining \eqref{eq:os-pasted-payoff} with \eqref{eq:Q-supermartingale} yields
\[
 V(s,x,\lambda)\geq J(s,x,\lambda;\widehat u,\widehat\tau)
 \geq\mathbb E Q_t^u-e^{-c(t-s)}\varepsilon.
\]
Letting $\varepsilon\downarrow0$ and recalling $V(T,\cdot)=h$, we get
\begin{equation}\label{eq:os-deterministic-bound}
 \mathbb E Q_t^u\leq V(s,x,\lambda),\qquad s\leq t\leq T,\quad u\in\mathcal U_s.
\end{equation}

Now let $s\leq t<t'\leq T$. By \eqref{eq:noise-section} and
\eqref{eq:os-restart}, for almost every history $\omega$,
\[
\begin{aligned}
 &e^{c(t-s)}\big(\mathbb E[Q_{t'}^u\mid\mathcal F_t^s]-Q_t^u\big)(\omega)\\
 &=\mathbb E^0\bigg[\int_0^{t'-t}e^{-c\ell}
      f\bigl(t+\ell,Z_\ell^{t,\omega},L_\ell^{\Lambda_t(\omega)},u_\ell^{0,t,\omega}\bigr)\,\dd \ell
   +e^{-c(t'-t)}V\bigl(t',Z_{t'-t}^{t,\omega},L_{t'-t}^{\Lambda_t(\omega)}\bigr)\bigg]\\
 &\quad -V(t,X_t^u(\omega),\Lambda_t(\omega))\leq0.
\end{aligned}
\]
Here the inequality follows by applying \eqref{eq:os-deterministic-bound}
at $(t,X_t^u(\omega),\Lambda_t(\omega))$ with the control
$u^{0,t,\omega}_{r-t}\circ\Theta_t$, $t<r\leq T$.
The path regularity and the bound follow from
Proposition~\ref{prop:os-continuity} and \eqref{eq:elementary-value-bounds}.
\end{proof}

\begin{theorem}[Dynamic programming principle]\label{thm:os-dpp}
Given $(u,\tau)\in\mathcal U_s\times\mathcal T^s_{[s,T]}$, choose any
$\upsilon=\upsilon^{u,\tau}\in\mathcal T^s_{[s,T]}$ and define
\begin{equation}\label{eq:joint-payoff}
\begin{aligned}
 \mathcal D_\upsilon(u,\tau)=\mathbb E\bigg[
 &\int_s^{\tau\wedge\upsilon}e^{-c(r-s)}f(r,X_r^u,\Lambda_r,u_r)\,\dd r+\mathbf1_{\{\tau<\upsilon\}}e^{-c(\tau-s)}h(X_\tau^u,\Lambda_\tau)\\
 &+\mathbf1_{\{\tau\geq\upsilon\}}e^{-c(\upsilon-s)}
                V(\upsilon,X_\upsilon^u,\Lambda_\upsilon)\bigg].
\end{aligned}
\end{equation}
Then
\begin{equation}\label{eq:os-dpp}
 V(s,x,\lambda)=\sup_{(u,\tau)\in\mathcal U_s\times\mathcal T^s_{[s,T]}}\mathcal D_{\upsilon^{u,\tau}}(u,\tau).
\end{equation}
More precisely,
\begin{equation}\label{eq:dpp-gap}
 J(s,x,\lambda;u,\tau)\leq\mathcal D_\upsilon(u,\tau)
 \leq V(s,x,\lambda)-\mathbb E\bigl[\mathbf1_{\{\tau<\upsilon\}}\mathcal P_\tau^u\bigr],
\end{equation}
where $\mathcal P_t^u=e^{-c(t-s)}(V-h)(t,X_t^u,\Lambda_t)$ is the discounted
continuation premium.
\end{theorem}

\begin{proof}
In view of \eqref{eq:Q-supermartingale} and \eqref{eq:joint-payoff},
we have
\[
 \mathcal D_\upsilon(u,\tau)
 =\mathbb E Q_{\tau\wedge\upsilon}^u
 -\mathbb E\bigl[\mathbf1_{\{\tau<\upsilon\}}\mathcal P_\tau^u\bigr].
\]
Since $\mathcal P_\tau^u\geq0$, optional sampling in
Lemma~\ref{lem:Q-super} at $s\leq\tau\wedge\upsilon\leq\tau$ gives
\begin{equation}\label{eq:os-dpp-decomposition}
\begin{aligned}
 J(s,x,\lambda;u,\tau)
 &=\mathbb E Q_\tau^u-\mathbb E\mathcal P_\tau^u\\
 &\leq\mathbb E Q_{\tau\wedge\upsilon}^u-\mathbb E\mathcal P_\tau^u\\
 &\leq\mathcal D_\upsilon(u,\tau)\\
 &\leq V(s,x,\lambda)-\mathbb E\bigl[\mathbf1_{\{\tau<\upsilon\}}\mathcal P_\tau^u\bigr],
\end{aligned}
\end{equation}
where we have used $Q_s^u=V(s,x,\lambda)$ in the last inequality.
Taking the supremum in \eqref{eq:dpp-gap}, with $\upsilon^{u,\tau}$
chosen separately for each pair, we obtain \eqref{eq:os-dpp}.
\end{proof}

\begin{remark}
It is worth mentioning that \eqref{eq:dpp-gap} allows us to choose
the intermediate stopping time in \eqref{eq:os-dpp} separately
for each pair $(u,\tau)$.
For a common $\upsilon$, \eqref{eq:joint-payoff}--\eqref{eq:os-dpp}
have the form of Pham~\cite[Proposition~3.1]{Pham1998}.
In the fixed-horizon problem of Li, Wang and Xi~\cite[Theorem~4.6]{LiWangXi}, the intermediate time may depend on $u$.
Here it may also depend on $\tau$.
\end{remark}

By Theorem~\ref{thm:os-dpp}, we may continue without loss of value
as long as $V-h$ stays bounded away from zero. This is an analogue of
Pham~\cite[Proposition~3.2]{Pham1998}.

\begin{samepage}
\begin{corollary}\label{cor:os-forced-continuation}
Let $\upsilon^u\in\mathcal T^s_{[s,T]}$ for each $u\in\mathcal U_s$. Suppose that
for some $\eta>0$,
\[
 \mathbb P\big((V-h)(t,X_t^u,\Lambda_t)\geq\eta
              \text{ for all }s\leq t<\upsilon^u\big)=1,\qquad u\in\mathcal U_s .
\]
Then
\begin{equation}\label{eq:os-forced-continuation}
 V(s,x,\lambda)=\sup_{u\in\mathcal U_s}\mathbb E Q_{\upsilon^u}^u.
\end{equation}
In particular, for $\tau_\eta^u=\inf\{t\in[s,T]:
 (V-h)(t,X_t^u,\Lambda_t)<\eta\}$,
\[
 0\leq V(s,x,\lambda)-\sup_{u\in\mathcal U_s} J(s,x,\lambda;u,\tau_\eta^u)\leq\eta .
\]
\end{corollary}
\end{samepage}

\begin{proof}
For an $\varepsilon$-optimal pair $(u,\tau)$, it follows from
\eqref{eq:dpp-gap} and the gap condition that
\begin{equation}\label{eq:os-early-stop}
 \eta e^{-cT}\mathbb P(\tau<\upsilon^u)
 \leq\mathbb E\bigl[\mathbf1_{\{\tau<\upsilon^u\}}\mathcal P_\tau^u\bigr]
 \leq V(s,x,\lambda)-\mathcal D_{\upsilon^u}(u,\tau)
 \leq\varepsilon.
\end{equation}
Since $|Q^u|,|Q^u-\mathcal P^u|\leq C_{f,h}$, we deduce from
Lemma~\ref{lem:Q-super}, \eqref{eq:dpp-gap} and \eqref{eq:os-early-stop} that
\[
\begin{aligned}
 V(s,x,\lambda)
 &\geq\sup_{\tilde u\in\mathcal U_s}\mathbb E Q_{\upsilon^{\tilde u}}^{\tilde u}
    \geq\mathbb E Q_{\upsilon^u}^u\\
 &=\mathcal D_{\upsilon^u}(u,\tau)+
   \mathbb E\Bigl[\mathbf1_{\{\tau<\upsilon^u\}}
        \bigl(Q_{\upsilon^u}^u-Q_\tau^u+\mathcal P_\tau^u\bigr)\Bigr]\\
 &\geq\mathcal D_{\upsilon^u}(u,\tau)-2C_{f,h}\mathbb P(\tau<\upsilon^u)\\
 &\geq V(s,x,\lambda)-\varepsilon(1+2C_{f,h}e^{cT}/\eta).
\end{aligned}
\]
This proves \eqref{eq:os-forced-continuation} upon letting
$\varepsilon\downarrow0$.

Since $V(T,\cdot)=h$ and the gap process is right continuous,
$\tau_\eta^u\in\mathcal T^s_{[s,T]}$ and
$(V-\nobreak h)\bigl(\tau_\eta^u,\allowbreak X_{\tau_\eta^u}^u,\Lambda_{\tau_\eta^u}\bigr)\leq\eta$.
Taking $\upsilon^u=\tau_\eta^u$ in \eqref{eq:os-forced-continuation} yields
\[
 V(s,x,\lambda)-\eta
 \leq\sup_{u\in\mathcal U_s}\mathbb E\Bigl[Q_{\tau_\eta^u}^u-\mathcal P_{\tau_\eta^u}^u\Bigr]
 =\sup_{u\in\mathcal U_s} J(s,x,\lambda;u,\tau_\eta^u)\leq V(s,x,\lambda).
\]
\end{proof}

For first entry into the stopping region, see Peskir and
Shiryaev~\cite[Chapter~I]{PeskirShiryaev2006}. In the uncontrolled
case Shao and Tian~\cite{ShaoTian2021} obtain an $\eta$-optimal
stopping time by allowing a gap of at most $\eta$. Here the
bound in Corollary~\ref{cor:os-forced-continuation} holds after
optimization over $u$. Choosing $u$ so that $J(s,x,\lambda;u,\tau_\eta^u)$
is within $\varepsilon$ of the supremum gives an
$(\eta+\varepsilon)$-optimal pair $(u,\tau_\eta^u)$.

Since the control may be changed after $t$, $Q^u$ need not be
the Snell envelope for the fixed control $u$. Nevertheless, the
following criterion for joint optimality is analogous to that
of Karatzas and Shreve~\cite[Theorem~D.9]{KaratzasShreve1998}.

\begin{corollary}\label{cor:joint-optimality}
An admissible pair $(u,\tau)$ is optimal for \eqref{eq:value} if and
only if $(Q_{t\wedge\tau}^u)_{s\leq t\leq T}$ is an
$\mathbb F^s$-martingale and
\[
 V(\tau,X_\tau^u,\Lambda_\tau)=h(X_\tau^u,\Lambda_\tau)
 \quad\text{a.s.}
\]
\end{corollary}

\begin{proof}
By \eqref{eq:os-dpp-decomposition},
\[
 V(s,x,\lambda)-J(s,x,\lambda;u,\tau)
 = Q_s^u-\mathbb E Q_\tau^u
 +\mathbb E\big[e^{-c(\tau-s)}(V-h)(\tau,X_\tau^u,\Lambda_\tau)\big].
\]
Both terms are nonnegative by Lemma~\ref{lem:Q-super} and $V\geq h$.
The assertion follows since a supermartingale with constant
expectation is a martingale.
\end{proof}

\subsection{Viscosity characterization}

In Pham~\cite[Theorem~3.1]{Pham1998} the test function touches
the value function globally. Under Definition~\ref{def:viscosity}
it may be undefined at the post-jump state. We therefore stop
no later than the first arrival and use $V$ itself at a jump.

Let $\phi$ be of class $C^{1,2}$ on a neighborhood of
$K=[s,s+\delta_0]\times\overline B_{r_0}(x,\lambda)\subset
(0,T)\times\mathbb R^n\times\mathbb R^+$, where $\delta_0,r_0>0$.
Omitting the jumps in \eqref{eq:hawkes-intensity} and
\eqref{eq:state} under the same control $u\in\mathcal U_s$, we obtain
\[
 \widehat X_t=x+\int_s^t g\bigl(r,\widehat X_r,u_r\bigr)\,\dd r
             +\int_s^t\sigma\bigl(r,\widehat X_r,u_r\bigr)\,\dd W_r,
\]
and the intensity follows the deterministic path
$\widehat\Lambda_t=\lambda_\infty+(\lambda-\lambda_\infty)e^{-\alpha(t-s)}$.
For $0<\delta\leq \delta_0$ set
\begin{equation}\label{eq:os-first-cut}
 \upsilon^u=(s+\delta)\wedge S_1\wedge\tau_{\mathrm{loc}}^u,
\end{equation}
where $S_1$ is the first arrival after $s$ and
$\tau_{\mathrm{loc}}^u=\inf\bigl\{t\in[s,T]:|(\widehat X_t,\widehat\Lambda_t)-(x,\lambda)|
\geq r_0\bigr\}$, with $\inf\varnothing=\infty$. Then
$(X^u_{t-},\Lambda_{t-})=\bigl(\widehat X_t,\widehat\Lambda_t\bigr)$
for $s<t\leq\upsilon^u$.

\begin{lemma}\label{lem:os-first-arrival}
For $\upsilon=\upsilon^u$ as in \eqref{eq:os-first-cut}, we have
\begin{equation}\label{eq:os-first-arrival-identity}
\begin{aligned}
 &\mathbb E\bigg[\int_s^\upsilon e^{-c(r-s)}f(r,X_r^u,\Lambda_r,u_r)\,\dd r
      +e^{-c(\upsilon-s)} \Phi_\upsilon\bigg]-\phi(s,x,\lambda)\\
 &=\mathbb E\int_s^\upsilon e^{-c(r-s)}
 \big[\mathscr D^{u_r}\phi+\widehat\Lambda_r(V-\phi)\big]
                \bigl(r,\widehat X_r,\widehat\Lambda_r\bigr)\,\dd r ,
\end{aligned}
\end{equation}
in which, for $u\in U$, we write
\[
 \mathscr D^u\phi=\partial_t\phi+\mathcal A^u\phi-c\phi
                 +\mathcal I^u V+f(\cdot,u)
\]
and
\[
 \Phi_\upsilon=
 \begin{cases}
 \phi\bigl(\upsilon,\widehat X_\upsilon,\widehat\Lambda_\upsilon\bigr),&\upsilon<S_1,\\
 V(\upsilon,X_\upsilon^u,\Lambda_\upsilon),&\upsilon=S_1.
 \end{cases}
\]
Moreover, for fixed $K$ and all sufficiently small $\delta>0$,
we have uniformly in $u\in\mathcal U_s$
\begin{equation}\label{eq:os-cut-length}
 \mathbb E(\upsilon^u-s)\geq\delta(1-C\delta)\geq\delta/2.
\end{equation}
\end{lemma}

\begin{proof}
Since the coefficients of the continuous motion are bounded on
$K\times U$, It\^o's formula gives
\begin{equation}\label{eq:os-stopped-ito}
\begin{aligned}
 &\mathbb E\Bigl[e^{-c(\upsilon-s)}
       \phi\bigl(\upsilon,\widehat X_\upsilon,\widehat\Lambda_\upsilon\bigr)\Bigr]
       -\phi(s,x,\lambda)\\
 &=\mathbb E\int_s^\upsilon e^{-c(r-s)}
       (\partial_t\phi+\mathcal A^{u_r}\phi-c\phi)
           \bigl(r,\widehat X_r,\widehat\Lambda_r\bigr)\,\dd r.
\end{aligned}
\end{equation}
On $\{\upsilon=S_1\}$ we must replace $\phi$ before the jump by
$V$ after it. As there is at most one arrival in $(s,\upsilon]$,
compensating the bounded predictable integrand below gives
\begin{equation}\label{eq:os-jump-correction}
\begin{aligned}
 &\mathbb E\Big[e^{-c(\upsilon-s)}
       \big(\Phi_\upsilon-\phi\bigl(\upsilon,\widehat X_\upsilon,\widehat\Lambda_\upsilon\bigr)\big)\Big]\\
 &=\mathbb E\int_{(s,\upsilon]\times E} e^{-c(r-s)}
 \Bigl[V\bigl(r,\Gamma(r,\widehat X_r,\widehat\Lambda_r,u_r,z)\bigr)
       -\phi\bigl(r,\widehat X_r,\widehat\Lambda_r\bigr)\Bigr]N(\dd r,\dd z)\\
 &=\mathbb E\int_s^\upsilon e^{-c(r-s)}\widehat\Lambda_r
       \int_E\Bigl[V\bigl(r,\Gamma(r,\widehat X_r,\widehat\Lambda_r,u_r,z)\bigr)
                      -\phi\bigl(r,\widehat X_r,\widehat\Lambda_r\bigr)\Bigr]m(\dd z)\,\dd r\\
 &=\mathbb E\int_s^\upsilon e^{-c(r-s)}
       \big[\mathcal I^{u_r}V+\widehat\Lambda_r(V-\phi)\big]
                         \bigl(r,\widehat X_r,\widehat\Lambda_r\bigr)\,\dd r .
\end{aligned}
\end{equation}
Here we used $\Lambda_{r-}=\widehat\Lambda_r$ for $s<r\leq\upsilon$
and the definition of $\mathcal I^u$ in \eqref{eq:operators}.
Combining \eqref{eq:os-stopped-ito} with \eqref{eq:os-jump-correction}
and adding the running reward yields \eqref{eq:os-first-arrival-identity}.

It remains to estimate $\mathbb E(\upsilon^u-s)$ uniformly in $u$.
By Doob's inequality and boundedness of the coefficients on $K\times U$,
\begin{equation}\label{eq:os-exit-probability}
 r_0^2\,\mathbb P(\tau_{\mathrm{loc}}^u<s+\delta)
 \leq\mathbb E\sup_{s\leq t\leq(s+\delta)\wedge\tau_{\mathrm{loc}}^u}
           |(\widehat X_t,\widehat\Lambda_t)-(x,\lambda)|^2
 \leq C(\delta^2+\delta).
\end{equation}
Since $\mathbb P(S_1<s+\delta)\leq\delta(\lambda\vee\lambda_\infty)$,
\eqref{eq:os-exit-probability} gives
$\mathbb E(\upsilon^u-s)\geq\delta\,\mathbb P(\upsilon^u=s+\delta)
\geq\delta(1-C\delta)$, proving \eqref{eq:os-cut-length}.
\end{proof}

\begin{theorem}[Viscosity characterization]\label{thm:os-viscosity}
The value function $V$ is a bounded continuous viscosity solution
of \eqref{eq:obstacle}.
\end{theorem}

\begin{proof}
By Proposition~\ref{prop:os-continuity} and
\eqref{eq:elementary-value-bounds}, $V$ is bounded and continuous,
$V\geq h$ and $V(T,\cdot)=h$. Moreover, $\mathscr D^u\phi$
in Lemma~\ref{lem:os-first-arrival} is
continuous on $K\times U$ by \eqref{eq:operators} and
Assumptions~\ref{ass:diffusion}--\ref{ass:rewards}.

Suppose first that $V-\phi$ attains a local minimum of zero at
$(s,x,\lambda)$. If $\mathscr D^u\phi(s,x,\lambda)>0$ for some $u\in U$,
we can choose a constant $a>0$ and shrink $K$ so that
$V\geq\phi$ and $\mathscr D^u\phi\geq a$ on $K$. Taking the constant
control with value $u$ and $\upsilon=\upsilon^u$ as in
\eqref{eq:os-first-cut}, we have
$V(\upsilon,X_\upsilon^u,\Lambda_\upsilon)\geq\Phi_\upsilon$,
with equality on $\{\upsilon=S_1\}$.
Applying optional sampling in Lemma~\ref{lem:Q-super} and using
\eqref{eq:os-first-arrival-identity} and \eqref{eq:os-cut-length},
we obtain for all sufficiently small $\delta$
\[
\begin{aligned}
 0&\geq\mathbb E Q_\upsilon^u-V(s,x,\lambda)\\
 &\geq\mathbb E\int_s^\upsilon e^{-c(r-s)}
       \bigl[\mathscr D^u\phi+\widehat\Lambda_r(V-\phi)\bigr]
                   \bigl(r,\widehat X_r,\widehat\Lambda_r\bigr)\,\dd r\\
 &\geq a e^{-cT}\mathbb E(\upsilon-s)
 \geq \tfrac12 a e^{-cT}\delta>0.
\end{aligned}
\]
This contradiction proves the supersolution property.

Suppose next that $V-\phi$ attains a local maximum of zero at
$(s,x,\lambda)$. By Definition~\ref{def:viscosity} it suffices to
consider $V(s,x,\lambda)>h(x,\lambda)$. If
$\sup_{u\in U}\mathscr D^u\phi(s,x,\lambda)<0$, continuity and compactness
of $U$ allow us to choose constants $b,\eta>0$ and shrink $K$
so that $V\leq\phi$, $V-h\geq\eta$ on $K$ and
\begin{equation}\label{eq:os-upper-contact}
 \sup_{(t,x',\mu,u)\in K\times U}\mathscr D^u\phi(t,x',\mu)\leq-b .
\end{equation}
Up to $\upsilon^u$ the continuous path stays in $K$ and
$V(\upsilon^u,X_{\upsilon^u}^u,\Lambda_{\upsilon^u})\leq\Phi_{\upsilon^u}$,
with equality at a jump. Applying \eqref{eq:os-forced-continuation}
and using \eqref{eq:os-first-arrival-identity} and \eqref{eq:os-upper-contact},
we obtain
\[
\begin{aligned}
 0&=\sup_{u\in\mathcal U_s}\mathbb E Q_{\upsilon^u}^u-V(s,x,\lambda)\\
 &\leq\sup_{u\in\mathcal U_s}\mathbb E\int_s^{\upsilon^u} e^{-c(r-s)}
 \mathscr D^{u_r}\phi\bigl(r,\widehat X_r,\widehat\Lambda_r\bigr)\,\dd r\\
 &\leq-b e^{-cT}\inf_{u\in\mathcal U_s}\mathbb E(\upsilon^u-s)
 \leq-\tfrac12 b e^{-cT}\delta,
\end{aligned}
\]
where the last inequality follows from the uniform estimate
\eqref{eq:os-cut-length}. This contradiction proves the subsolution
property.
\end{proof}

\section{Comparison and uniqueness}
\label{sec:comparison}

For a general Hawkes kernel, Wang and Pang~\cite[Theorem~3.10]{WangPang2026}
prove a comparison principle on the space of counting measures
recording the ages of past arrivals. Here the current intensity
$\lambda$ suffices. It enters the jump operator \eqref{eq:operators}
both as a factor outside the integral and through the new intensity
$\lambda+\beta$.

The quadratic localization used by Pham~\cite[proof of Theorem~4.1]{Pham1998}
may have an infinite jump integral here. We use the same function
as in the proof of Lemma~\ref{lem:elapsed-stability}.

For $F$ as in Lemma~\ref{lem:slow-growth}, put
\[
 P(x,\lambda)=1+F(x)+\lambda+\lambda^{-1}.
\]
Then $P$ has compact sublevel sets in $\mathbb R^n\times\mathbb R^+$.
By Assumption~\ref{ass:diffusion}, \eqref{eq:slow-properties},
\eqref{eq:slow-increment} and \eqref{eq:slow-envelope-bound}, it holds that
\[
 \mathcal L^u F
 \leq |g(t,x,u)|\,|DF(x)|
 +\tfrac12\|\sigma(t,x,u)\|_{\mathrm{HS}}^2\|D^2F(x)\|_{\mathrm{op}}
 +3\lambda\leq C(1+\lambda).
\]
Moreover,
\[
\begin{aligned}
 \mathcal L^u\bigl(\lambda+\lambda^{-1}\bigr)
 &=\alpha(\lambda_\infty-\lambda)\bigl(1-\lambda^{-2}\bigr)
     +\lambda\big[\beta+(\lambda+\beta)^{-1}-\lambda^{-1}\big]\\
 &\leq C\bigl(1+\lambda+\lambda^{-1}\bigr).
\end{aligned}
\]
Combining these bounds, we may choose a constant $a>0$ such that
$\mathcal L^u P\leq(a-1)P$ for all $u\in U$. It follows that
\begin{equation}\label{eq:comparison-strict-B}
 -\partial_t\mathscr B+c\mathscr B-\mathcal L^u\mathscr B
 =e^{a(T-t)}\big[(a+c)P-\mathcal L^u P\big]\geq\mathscr B,
 \qquad u\in U,
\end{equation}
where $\mathscr B(t,x,\lambda)=e^{a(T-t)}P(x,\lambda)$.

\begin{remark}
Even logarithmic growth may be too fast. For $F_0(x)=\log(1+x^2)$,
the mark law \eqref{eq:heavy-law} and the dynamics
\eqref{eq:application-state} give, at $x=0$ and $u=0$,
\[
 \lambda\int_E\big[F_0(-z)-F_0(0)\big]m(\dd z)
 =\lambda\int_e^\infty\frac{\log(1+z^2)}{z(\log z)^2}\,\dd z
 \geq 2\lambda\int_e^\infty\frac{\dd z}{z\log z}=\infty .
\]
There is a further difficulty in doubling the variables. Take
$\gamma(t,x,u,z)=\sqrt{|x|}+x^2$, $x=\varepsilon$ and $x'=0$.
Then $|x-x'|^2/\varepsilon=\varepsilon\to0$, whereas after a
common jump
\[
 \frac{|x+\gamma(t,x,u,z)-x'-\gamma(t,x',u,z)|^2}{\varepsilon}
 =\frac{\bigl(\varepsilon+\sqrt{\varepsilon}+\varepsilon^2\bigr)^2}
 {\varepsilon}\longrightarrow1.
\]
\end{remark}

We shall therefore compare the jump integrals at the common limit
of the maximizing points.

\begin{theorem}[Comparison]
\label{thm:os-comparison}
Suppose that Assumptions~\ref{ass:diffusion}--\ref{ass:rewards} hold. Let $\underline v$ be a bounded upper
semicontinuous viscosity subsolution of~\eqref{eq:obstacle} and
$\overline v$ a bounded lower semicontinuous viscosity supersolution.
Then $\underline v\leq\overline v$ on $(0,T]\times\mathbb R^n\times\mathbb R^+$.
This also holds at $t=0$ if both functions are right continuous there
for each $(x,\lambda)\in\mathbb R^n\times\mathbb R^+$.
\end{theorem}

\begin{proof}
We perturb the supersolution by $\mathscr B$ and double the
variables. The perturbation confines the maximizing points to a
compact set and provides an integrable bound on the jump increments.
This allows us to pass to a common limit before comparing the jump
integrals.

First, $\overline v\geq h$ on $(0,T]\times\mathbb R^n\times\mathbb R^+$.
Indeed, for an interior point $(t_0,x_0,\lambda_0)$, let
$(t_j,x_j,\lambda_j)$ minimize
\[
 \overline v(t,x,\lambda)+j\big(|t-t_0|^2+|x-x_0|^2+|\lambda-\lambda_0|^2\big)
\]
on a closed ball centered at $(t_0,x_0,\lambda_0)$ in the interior.
By boundedness the minimizers converge to the center. Hence for
large $j$ the supersolution property yields
\[
 \overline v(t_0,x_0,\lambda_0)\geq\overline v(t_j,x_j,\lambda_j)
 \geq h(x_j,\lambda_j)\longrightarrow h(x_0,\lambda_0).
\]
At $T$ the assertion follows from the terminal condition.

Fix $\nu,\iota>0$. For $0<t\leq T$ let
$\underline v_\nu(t,x,\lambda)=\underline v(t,x,\lambda)-\nu/t$ and
\begin{equation}\label{eq:comparison-perturbed-functions}
 \overline v_\iota(t,x,\lambda)=\overline v(t,x,\lambda)
      +\iota\mathscr B(t,x,\lambda)\geq h(x,\lambda)+\iota\mathscr B(t,x,\lambda).
\end{equation}
We shall prove by contradiction that $\underline v_\nu\leq\overline v_\iota$.
Suppose that
\[
 M_{\nu,\iota}=\sup_{(t,x,\lambda)\in(0,T]\times\mathbb R^n\times\mathbb R^+}
       [\underline v_\nu(t,x,\lambda)-\overline v_\iota(t,x,\lambda)]>0.
\]

To compare the jump terms we first observe that, although
$\overline v_\iota$ is unbounded, its increments at jumps are locally
dominated by an integrable function of the mark. Indeed, by
\eqref{eq:jump-map},
\[
 P(\Gamma(t,x,\lambda,u,z))-P(x,\lambda)
 =F(x+\gamma(t,x,u,z))-F(x)+\beta-\frac{\beta}{\lambda(\lambda+\beta)} .
\]
Noting that $\nu/t$ cancels at a jump, we deduce from
\eqref{eq:slow-increment} that on compact subsets of
$(0,T]\times\mathbb R^n\times\mathbb R^+$, uniformly in $u$,
\begin{equation}
 |q(t,\Gamma(t,x,\lambda,u,z))-q(t,x,\lambda)|\leq C(1+\varrho(z)),
 \qquad q\in\{\underline v_\nu,\overline v_\iota\}.
 \label{eq:comparison-integrable-envelopes}
\end{equation}
Let $q=\underline v_\nu$ or $-\overline v_\iota$. If
$(t_j,x_j,\lambda_j,u_j)\to(t,x,\lambda,u)$ with $t>0$ and
$q(t_j,x_j,\lambda_j)\to q(t,x,\lambda)$, then in view of
\eqref{eq:comparison-integrable-envelopes} and the upper semicontinuity
of $q$, it follows from Assumption~\ref{ass:jumps} and Fatou's lemma that
\begin{equation}\label{eq:comparison-jump-limits}
\begin{aligned}
 \limsup_j\mathcal I^{u_j}q(t_j,x_j,\lambda_j)
 &\leq\int_E\limsup_j
 \lambda_j\Bigl[q\bigl(t_j,\Gamma(t_j,x_j,\lambda_j,u_j,z)\bigr)-q(t_j,x_j,\lambda_j)\Bigr]m(\dd z)\\
 &\leq\lambda\int_E\Bigl[q\bigl(t,\Gamma(t,x,\lambda,u,z)\bigr)-q(t,x,\lambda)\Bigr]m(\dd z)\\
 &=\mathcal I^u q(t,x,\lambda).
\end{aligned}
\end{equation}

We next derive the viscosity inequalities for the perturbed functions.
If $\phi$ touches $\underline v_\nu$ from above at an interior
point where $\underline v_\nu>h$, then testing $\underline v$ with
$\phi+\nu/t$ in Definition~\ref{def:viscosity} gives
\[
 -\partial_t\phi+c\underline v_\nu
 \leq\sup_{u\in U}[\mathcal A^u\phi+\mathcal I^u\underline v_\nu+f(\cdot,u)]
       -\nu/t^2-c\nu/t .
\]
On the other hand, if $\psi$ touches $\overline v_\iota$ from below,
we may test $\overline v$ with $\psi-\iota\mathscr B$. It then follows
from \eqref{eq:comparison-strict-B} that, for every $u\in U$,
\begin{equation}\label{eq:comparison-test-inequalities}
\begin{aligned}
 -\partial_t\psi+c\overline v_\iota
 &\geq\mathcal A^u\psi+\mathcal I^u\overline v_\iota+f(\cdot,u)
 +\iota[-\partial_t\mathscr B+c\mathscr B-\mathcal L^u\mathscr B]\\
 &\geq\mathcal A^u\psi+\mathcal I^u\overline v_\iota+f(\cdot,u)+\iota\mathscr B .
\end{aligned}
\end{equation}

We use second-order jets in all variables as in
\cite[Section~2]{CrandallIshiiLions1992}. Since only the $x$-block
of the Hessian enters the equation, we write
\begin{equation}\label{eq:comparison-hamiltonian}
\begin{aligned}
 \mathcal H_q^u(t,x,\lambda,p_x,p_\lambda,\Sigma)
 &=g(t,x,u)\cdot p_x+\alpha(\lambda_\infty-\lambda)p_\lambda
   +\tfrac12\operatorname{tr}\Bigl[\bigl(\sigma\sigma^\top\bigr)(t,x,u)\Sigma\Bigr]\\
 &\quad+\mathcal I^u q(t,x,\lambda)+f(t,x,\lambda,u),
\end{aligned}
\end{equation}
where $(p_t,p_x,p_\lambda)\in\mathbb R\times\mathbb R^n\times\mathbb R$
is the gradient, $\Sigma$ is the symmetric $n\times n$ Hessian block
in $x$, and $q$ stands for $\underline v_\nu$ or $\overline v_\iota$.

We claim that at an interior point where $\underline v_\nu>h$,
every closed upper jet of $\underline v_\nu$ satisfies
\begin{equation}\label{eq:closed-perturbations}
 -p_t+c\underline v_\nu(t,x,\lambda)
 \leq \max_{u\in U}\mathcal H^u_{\underline v_\nu}(t,x,\lambda,p_x,p_\lambda,\Sigma).
\end{equation}
For an ordinary upper jet this follows from the test inequality
since $-\nu/t^2-c\nu/t\leq0$. The maximum is attained by
\eqref{eq:comparison-jump-limits} and compactness of $U$.
For a closed upper jet take approximating jets at
$(t_j,x_j,\lambda_j)\to(t,x,\lambda)$ with
$(p_{t,j},p_{x,j},p_{\lambda,j},\Sigma_j)\to(p_t,p_x,p_\lambda,\Sigma)$
and $\underline v_\nu(t_j,x_j,\lambda_j)\to\underline v_\nu(t,x,\lambda)$.
Then $\underline v_\nu>h$ at these points for large $j$.
Choosing maximizing actions $u_j\to\bar u$ along a subsequence,
we deduce from \eqref{eq:comparison-jump-limits} that
\[
 -p_t+c\underline v_\nu(t,x,\lambda)
 \leq\limsup_j \mathcal H^{u_j}_{\underline v_\nu}(t_j,x_j,\lambda_j,p_{x,j},p_{\lambda,j},\Sigma_j)
 \leq \mathcal H^{\bar u}_{\underline v_\nu}(t,x,\lambda,p_x,p_\lambda,\Sigma).
\]
For a closed lower jet of $\overline v_\iota$, we may keep $u$ fixed
in \eqref{eq:comparison-test-inequalities}. Taking the lower limit
and using \eqref{eq:comparison-jump-limits} with $q=-\overline v_\iota$,
we obtain
\begin{equation}\label{eq:closed-lower}
 -p_t+c\overline v_\iota(t,x,\lambda)
 \geq \mathcal H^u_{\overline v_\iota}(t,x,\lambda,p_x,p_\lambda,\Sigma)
       +\iota\mathscr B(t,x,\lambda),\qquad u\in U.
\end{equation}

We now double the variables. For $\varepsilon,\delta>0$ consider
\begin{equation}
 \underline v_\nu(t,x,\lambda)-\overline v_\iota(t',x',\mu)
 -\frac{|x-x'|^2+|\lambda-\mu|^2}{2\varepsilon}-\frac{|t-t'|^2}{2\delta}
 \label{eq:comparison-doubling}
\end{equation}
on $\big((0,T]\times\mathbb R^n\times\mathbb R^+\big)^2$.
Its supremum is at least $M_{\nu,\iota}>0$. Wherever
\eqref{eq:comparison-doubling} is positive, we have, by
\eqref{eq:comparison-perturbed-functions},
\begin{equation}\label{eq:comparison-localization}
 \frac{\nu}{t}+\iota P(x',\mu)+\frac{|x-x'|^2+|\lambda-\mu|^2}{2\varepsilon}
       +\frac{|t-t'|^2}{2\delta}\leq C_0,
\end{equation}
where $C_0=1+\|\underline v\|_\infty+\|\overline v\|_\infty$.
Thus $t\geq\nu/C_0$, $\mu\geq\iota/C_0$ and $P(x',\mu)\leq C_0/\iota$.
It follows from \eqref{eq:comparison-localization} that for small
$\varepsilon,\delta$ both points lie in a fixed compact cylinder
in $(0,T]\times\mathbb R^n\times\mathbb R^+$. By upper semicontinuity
the maximum is attained, say at $(t,x,\lambda)$ and $(t',x',\mu)$.

Since $g$ and $\sigma$ need only be continuous in time, we take
$0<\delta=\delta(\varepsilon)\leq\varepsilon$ so small that
$\omega_0\Bigl(\sqrt{2C_0\delta}\Bigr)\leq\varepsilon$, where $\omega_0$ is
their common modulus of continuity in time on this cylinder,
uniformly in $u$. In view of \eqref{eq:comparison-localization}, along
a sequence $\varepsilon\downarrow0$ the maximizing points
$(t,x,\lambda)$ and $(t',x',\mu)$ converge to a common limit
$(t_*,x_*,\lambda_*)$. As in
\cite[Lemma~3.1]{CrandallIshiiLions1992}, we have
\[
\begin{aligned}
 M_{\nu,\iota}
 &\leq\liminf [\underline v_\nu(t,x,\lambda)-\overline v_\iota(t',x',\mu)]\\
 &\leq\limsup\underline v_\nu(t,x,\lambda)-\liminf\overline v_\iota(t',x',\mu)\\
 &\leq\underline v_\nu(t_*,x_*,\lambda_*)-\overline v_\iota(t_*,x_*,\lambda_*)
 \leq M_{\nu,\iota}.
\end{aligned}
\]
Hence the difference attains its maximum at $(t_*,x_*,\lambda_*)$.
By semicontinuity we also have
\begin{equation}\label{eq:comparison-values}
 \big(\underline v_\nu(t,x,\lambda),\overline v_\iota(t',x',\mu)\big)
 \longrightarrow
 \big(\underline v_\nu(t_*,x_*,\lambda_*),\overline v_\iota(t_*,x_*,\lambda_*)\big).
\end{equation}
Comparing with the diagonal in \eqref{eq:comparison-doubling} gives
\begin{equation}
 0\leq\frac{|x-x'|^2+|\lambda-\mu|^2}{2\varepsilon}+\frac{|t-t'|^2}{2\delta}
 \leq \underline v_\nu(t,x,\lambda)-\overline v_\iota(t',x',\mu)-M_{\nu,\iota}\longrightarrow0.
\label{eq:comparison-penalty-limit}
\end{equation}
The terminal inequalities exclude $t_*=T$. Moreover,
$\underline v_\nu(t_*,x_*,\lambda_*)=\overline v_\iota(t_*,x_*,\lambda_*)
+M_{\nu,\iota}>h(x_*,\lambda_*)$. It follows from
\eqref{eq:comparison-values} that $\underline v_\nu(t,x,\lambda)>h(x,\lambda)$
for all sufficiently small $\varepsilon$.

We now apply the theorem of sums~\cite[Theorem~3.2]{CrandallIshiiLions1992}
to \eqref{eq:comparison-doubling} in all variables with matrix
parameter $\varepsilon$. This gives a closed upper jet of $\underline v_\nu$
and a closed lower jet of $\overline v_\iota$ with the common gradient
\[
 (p_t,p_x,p_\lambda)=
 \left(\frac{t-t'}{\delta},\frac{x-x'}{\varepsilon},
                    \frac{\lambda-\mu}{\varepsilon}\right).
\]
Since the penalty has no mixed derivatives between $(x,x')$ and the
other variables, the $(x,x')$-block of the matrix inequality reads
\begin{equation}\label{eq:comparison-jet-blocks}
 \begin{pmatrix}\Sigma&0\\0&-\Sigma'\end{pmatrix}
\leq\frac3{\varepsilon}\begin{pmatrix}I_n&-I_n\\-I_n&I_n\end{pmatrix},
\end{equation}
where $I_n$ is the $n\times n$ identity matrix and $\Sigma,\Sigma'$ are the Hessian blocks
corresponding to $x$ and $x'$, respectively.
Applying \eqref{eq:comparison-jet-blocks} to the columns of
$\Bigl(\sigma(t,x,u)^\top,\sigma(t',x',u)^\top\Bigr)^\top$ and summing, we get
\begin{equation}\label{eq:comparison-trace-bound}
\operatorname{tr}\Bigl[\sigma(t,x,u)^\top \Sigma\sigma(t,x,u)
                 -\sigma(t',x',u)^\top \Sigma'\sigma(t',x',u)\Bigr]
 \quad\leq\frac3{\varepsilon}\|\sigma(t,x,u)-\sigma(t',x',u)\|_{\mathrm{HS}}^2 .
\end{equation}

Choose $u=u_\varepsilon$ attaining the maximum in
\eqref{eq:closed-perturbations} at $(t,x,\lambda)$. Subtracting
\eqref{eq:closed-lower} at $(t',x',\mu)$ with the same $u$ and
using \eqref{eq:comparison-hamiltonian} and
\eqref{eq:comparison-trace-bound}, we obtain
\begin{equation}
\begin{aligned}
 0<\iota
 &\leq c[\underline v_\nu(t,x,\lambda)-\overline v_\iota(t',x',\mu)]+\iota\mathscr B(t',x',\mu)\\
 &\leq \mathcal H^u_{\underline v_\nu}(t,x,\lambda,p_x,p_\lambda,\Sigma)
       -\mathcal H^u_{\overline v_\iota}(t',x',\mu,p_x,p_\lambda,\Sigma')\\
 &\leq\frac{[g(t,x,u)-g(t',x',u)]\cdot(x-x')-\alpha|\lambda-\mu|^2}
                   {\varepsilon}\\
 &\quad+\frac{3}{2\varepsilon}\|\sigma(t,x,u)-\sigma(t',x',u)\|_{\mathrm{HS}}^2
       +f(t,x,\lambda,u)-f(t',x',\mu,u)\\
 &\quad+\mathcal I^u\underline v_\nu(t,x,\lambda)-\mathcal I^u\overline v_\iota(t',x',\mu)\\
 &\leq C\frac{|x-x'|^2+\omega_0(|t-t'|)^2}{\varepsilon}
      +f(t,x,\lambda,u)-f(t',x',\mu,u)\\
 &\quad+\mathcal I^u\underline v_\nu(t,x,\lambda)-\mathcal I^u\overline v_\iota(t',x',\mu).
\end{aligned}
\label{eq:comparison-final}
\end{equation}
Here we used $c\geq0$ and $\mathscr B\geq1$ in the first inequality,
and Assumption~\ref{ass:diffusion} and Young's inequality in the last.
By the choice of $\delta$, \eqref{eq:comparison-localization} and
\eqref{eq:comparison-penalty-limit},
\[
 0\leq\frac{|x-x'|^2+\omega_0(|t-t'|)^2}{\varepsilon}
 \leq \frac{|x-x'|^2}{\varepsilon}+\varepsilon\longrightarrow0 .
\]
Since $U$ is compact, we may assume, along a further subsequence,
that $u_\varepsilon\to \widehat u\in U$. The difference of the
running rewards then tends to zero by continuity.

It remains to compare the jump integrals. In view of
\eqref{eq:comparison-values}, we may apply \eqref{eq:comparison-jump-limits}
to $\underline v_\nu$ and $-\overline v_\iota$ separately. Taking
the upper limit in \eqref{eq:comparison-final}, we arrive at
\[
\begin{aligned}
 0<\iota
 &\leq\limsup_{\varepsilon\downarrow0}\big[
 \mathcal I^{u_\varepsilon}\underline v_\nu(t,x,\lambda)-\mathcal I^{u_\varepsilon}\overline v_\iota(t',x',\mu)\big]\\
 &\leq\limsup_{\varepsilon\downarrow0}\mathcal I^{u_\varepsilon}\underline v_\nu(t,x,\lambda)
       +\limsup_{\varepsilon\downarrow0}\mathcal I^{u_\varepsilon}(-\overline v_\iota)(t',x',\mu)\\
 &\leq\mathcal I^{\widehat u}\underline v_\nu(t_*,x_*,\lambda_*)
       -\mathcal I^{\widehat u}\overline v_\iota(t_*,x_*,\lambda_*)\\
 &=\mathcal I^{\widehat u}(\underline v_\nu-\overline v_\iota)(t_*,x_*,\lambda_*)\\
 &=\lambda_*\int_E\Bigl[(\underline v_\nu-\overline v_\iota)
       \bigl(t_*,\Gamma(t_*,x_*,\lambda_*,\widehat u,z)\bigr)-M_{\nu,\iota}\Bigr]m(\dd z)\\
 &\leq0.
\end{aligned}
\]
Here the last inequality follows from the maximality of
$\underline v_\nu-\overline v_\iota$ at $(t_*,x_*,\lambda_*)$.
This contradiction proves $\underline v_\nu\leq\overline v_\iota$.
Letting $\nu,\iota\downarrow0$ gives $\underline v\leq\overline v$
for $t>0$, and right continuity gives the assertion at $t=0$.
\end{proof}

Combining Theorems~\ref{thm:os-viscosity} and~\ref{thm:os-comparison},
we obtain the following result.

\begin{corollary}
\label{cor:os-unique}
Under Assumptions~\ref{ass:diffusion}--\ref{ass:rewards}, the value function $V$ is the unique viscosity
solution of~\eqref{eq:obstacle} in $C_b([0,T]\times\mathbb R^n\times\mathbb R^+)$.
\end{corollary}

\section{Optimal operation and exit under self-exciting shocks}
\label{sec:application}

Consider the firm in the introduction. It may close its plant at
any time up to the expiry $T$ of its contract and recover the value
of the equipment net of removal costs. Cole et al.~\cite{ColeEtAl2019}
find that the least productive plants were most likely to exit
following damage in the Kobe earthquake. Their study of the Great
East Japan earthquake~\cite{ColeEtAl2017} links alternative transport
arrangements and supplier diversification to higher sales after the
disaster. Here the firm can limit its losses by taking precautions
but cannot influence the arrival of shocks.

\subsection{The exit problem and the stopping region}

Let $n=d=1$ and $U=[0,1]$. Under an effort process $u\in\mathcal U_s$
on $[s,T]$, the operating performance of the plant relative to a
benchmark satisfies
\begin{equation}\label{eq:application-state}
 \dd X_t=(b_0u_t-\kappa X_{t-})\,\dd t+(\sigma_0+\sigma_1u_t)\,\dd W_t
       -\int_E z(1-\chi u_t)N(\dd t,\dd z),\qquad X_s=x ,
\end{equation}
where $b_0,\kappa,\sigma_0>0$, $\sigma_1\geq0$ and $0\leq\chi\leq1$.
Here $N$ and $\Lambda$ are given by \eqref{eq:hawkes}
and \eqref{eq:hawkes-intensity}, respectively, with $\Lambda_s=\lambda$.
The constant increment $\beta$ and exponential decay simplify the
triggering mechanism in Ogata~\cite[Section~2.3]{Ogata1988}. As in
Remark~\ref{rem:arrival-information}, the effort in place determines
the loss $z(1-\chi u_t)$, and the firm may exit upon observing both
the loss and the new intensity $\Lambda_{t-}+\beta$.

For the potential loss of production we take the mark law
\begin{equation}\label{eq:heavy-law}
 m(\dd z)=\frac{\dd z}{z(\log z)^2},\qquad z\in E=[e,\infty).
\end{equation}
In particular, $m((M,\infty))=1/\log M$ for $M\geq e$ and
$\int_E\log z\,m(\dd z)=\infty$.

For a fixed effort level $u\in[0,1]$, the net operating return
per unit of time is
\[
 f(x,\lambda,u)=R\tanh x-ku^2-D_f\frac{\lambda}{1+\lambda},
\]
where $R,k,D_f>0$ and the two deductions cover effort and
routine safety precautions, respectively. Chevalier et
al.~\cite{ChevalierEtAl2015} study project exit with stochastic
liquidation costs. Here a higher intensity raises the cost of
inspecting and removing equipment, so the net recovery is
\begin{equation}\label{eq:application-rewards}
 h(x,\lambda)=H+A\tanh x-D\frac{\lambda}{1+\lambda},
\end{equation}
where $H,A,D>0$ and $H>A+D$.

Assumptions~\ref{ass:diffusion}--\ref{ass:rewards} are satisfied.
Hence, by Corollary~\ref{cor:os-unique}, $V=V^\beta$ is the unique
bounded continuous viscosity solution of
\begin{equation}\label{eq:application-obstacle}
\begin{aligned}
 \min\Biggl\{&V-h,
 -V_t+cV-\alpha(\lambda_\infty-\lambda)V_\lambda\\
 &-\sup_{u\in[0,1]}\bigg[
 (b_0u-\kappa x)V_x+\tfrac12(\sigma_0+\sigma_1u)^2 V_{xx}
 +f(x,\lambda,u)\\
 &\hspace{20mm}+\lambda\int_E
 \left[V(t,x-z(1-\chi u),\lambda+\beta)-V(t,x,\lambda)\right]m(\dd z)
 \bigg]\Biggr\}=0
\end{aligned}
\end{equation}
on $(0,T)\times\mathbb R\times\mathbb R^+$, with $V(T,x,\lambda)=h(x,\lambda)$.

If we suppress losses with $z>M$ but retain all arrivals in
\eqref{eq:hawkes}, the resulting state $X^M$ satisfies $X_t^M\geq X_t$
under the same effort, by \eqref{eq:application-state}. Since both
rewards increase in $x$, it follows from \eqref{eq:os-truncation}
and \eqref{eq:heavy-law} that the corresponding value satisfies
\[
 0\leq V^{\beta,M}(s,x,\lambda)-V^\beta(s,x,\lambda)
 \leq C(1+\lambda)m((M,\infty))=\frac{C(1+\lambda)}{\log M},
 \qquad M\geq e .
\]

We now vary $\beta$ at fixed $\lambda$. By \eqref{eq:intensity-positive}
the law of the first shock is unchanged.

Let
\[
 \mathcal S_t^\beta=\bigl\{(x,\lambda)\in\mathbb R\times\mathbb R^+:
                    V^\beta(t,x,\lambda)=h(x,\lambda)\bigr\}
\]
be the stopping region and $\mathcal C_t^\beta$ its complement.
Since $V^\beta$ and $h$ vary in the same direction in each spatial
variable, their monotonicity alone does not yield a spatial
threshold. We therefore fix $(x,\lambda)$
and consider the earliest date at which immediate exit is optimal,
\[
 t_{\mathrm e}^\beta(x,\lambda)=\inf\bigl\{t\in[0,T]:(x,\lambda)\in\mathcal S_t^\beta\bigr\}.
\]

\begin{proposition}\label{prop:application-boundary}
The value $V^\beta(t,x,\lambda)$ is nondecreasing in $x$ and
nonincreasing in each of $t,\lambda$ and $\beta$. For any $\bar\beta>0$ and
$0\leq\beta_1\leq\beta_2\leq\bar\beta$,
\begin{equation}\label{eq:application-value-beta}
 0\leq V^{\beta_1}(t,x,\lambda)-V^{\beta_2}(t,x,\lambda)
 \leq C_{\bar\beta}(1+\lambda)(T-t)(\beta_2-\beta_1).
\end{equation}
Moreover,
\[
 (x,\lambda)\in\mathcal S_t^\beta
 \quad\Longleftrightarrow\quad t\geq t_{\mathrm e}^\beta(x,\lambda),
\]
where $t_{\mathrm e}^\beta$ is jointly lower semicontinuous in $(x,\lambda,\beta)$
and nonincreasing and right continuous in $\beta$. In particular,
$\mathcal S_{t_1}^{\beta_1}\subseteq\mathcal S_{t_2}^{\beta_2}$
whenever $t_1\leq t_2$ and $\beta_1\leq\beta_2$.
\end{proposition}

\begin{proof}
By time homogeneity the initial date enters \eqref{eq:os-elapsed-cost}
only through the remaining horizon. For $s\leq s'$, any reward
attainable at $s'$ with $(u^0,\vartheta)$ is attainable at $s$ with
$(u^0,\vartheta\wedge H_{s'})$. Thus \eqref{eq:os-elapsed-value}
implies that $V^\beta$ is nonincreasing in $t$.

Fix $s\in[0,T]$. For $x_1\geq x_2$, $\lambda_1\leq\lambda_2$ and
$\beta_1\leq\beta_2$, let $\bigl(X^{(i)},\Lambda^{(i)},N^{(i)}\bigr)$ correspond
to $(s,x_i,\lambda_i,\beta_i)$, $i=1,2$. We may use the same
$(u,\tau)$ for both systems since the filtration is generated by
$W$ and $\Pi$. Under the common thinning \eqref{eq:hawkes},
$\Lambda^{(1)}\leq\Lambda^{(2)}$ and $N^{(1)}\leq N^{(2)}$ as
in Section~\ref{sec:problem}. Hence, by \eqref{eq:application-state},
\begin{equation}\label{eq:application-order}
 X_t^{(1)}-X_t^{(2)}=e^{-\kappa(t-s)}(x_1-x_2)
 +\int_{(s,t]\times E}e^{-\kappa(t-r)}z(1-\chi u_r)
             \bigl(N^{(2)}-N^{(1)}\bigr)(\dd r,\dd z)\geq0.
\end{equation}
Both rewards increase in $x$ and decrease in $\lambda$. Thus
\eqref{eq:application-order} gives $J^{\beta_1}(s,x_1,\lambda_1;u,\tau)
\geq J^{\beta_2}(s,x_2,\lambda_2;u,\tau)$. Taking suprema over
$(u,\tau)$ gives the remaining monotonicity assertions.

Since $f$ and $h$ are Lipschitz in $\lambda$ with constants $D_f$
and $D$, respectively, \eqref{eq:application-value-beta} follows
from~\eqref{eq:general-excitation}.

By \eqref{eq:application-value-beta} and Proposition~\ref{prop:os-continuity},
$V^\beta-h$ is jointly continuous in $(t,x,\lambda,\beta)$. Its
monotonicity in $t$ and $\beta$ gives the asserted description and
inclusion of the stopping regions. Moreover,
\[
 \bigl\{(x,\lambda,\beta):t_{\mathrm e}^\beta(x,\lambda)>t\bigr\}
 =\bigl\{(x,\lambda,\beta):V^\beta(t,x,\lambda)>h(x,\lambda)\bigr\}
\]
is open for each $t$. Thus $t_{\mathrm e}^\beta$ is lower
semicontinuous and, being nonincreasing in $\beta$, right continuous
in $\beta$.
\end{proof}

In view of Proposition~\ref{prop:application-boundary} and
Corollary~\ref{cor:joint-optimality}, $(u,\tau)$ is optimal if and
only if $Q^u$ in \eqref{eq:Q-supermartingale} with $V=V^\beta$ is
a martingale up to $\tau$ and
\[
 \tau\geq t_{\mathrm e}^\beta(X_\tau^u,\Lambda_\tau)\quad\text{a.s.}
\]

\subsection{Strict expansion of the stopping region near maturity}

When is the inclusion in Proposition~\ref{prop:application-boundary}
strict? For a fixed effort $u\in[0,1]$, the instantaneous gain from
waiting is
\begin{equation}\label{eq:application-residual}
\begin{aligned}
 G_\beta^u(x,\lambda)
 & =\mathcal L_\beta^u h(x,\lambda)-ch(x,\lambda)+f(x,\lambda,u)\\
 & =A\big[b_0u-\kappa x-(\sigma_0+\sigma_1u)^2\tanh x\big]\operatorname{sech}^2x\\
 &\quad-\frac{D\alpha(\lambda_\infty-\lambda)}{(1+\lambda)^2}
 -\frac{D\lambda\beta}{(1+\lambda)(1+\lambda+\beta)}\\
 &\quad+A\lambda\int_E[\tanh(x-z(1-\chi u))-\tanh x]\,m(\dd z)
 -ch(x,\lambda)+f(x,\lambda,u),
\end{aligned}
\end{equation}
where $\mathcal L_\beta^u$ is the generator corresponding to
\eqref{eq:application-state} and \eqref{eq:hawkes-intensity}. Put
\[
 G_\beta(x,\lambda)=\max_{u\in[0,1]}G_\beta^u(x,\lambda).
\]
Here $G_\beta$ is continuous in $(x,\lambda,\beta)$ by dominated
convergence and compactness. The only term in
\eqref{eq:application-residual} involving $\beta$ is independent
of $u$. It follows from \eqref{eq:application-rewards} that for
$0\leq\beta_1<\beta_2$,
\begin{equation}\label{eq:application-beta}
\begin{aligned}
 G_{\beta_1}(x,\lambda)-G_{\beta_2}(x,\lambda)
 &=\lambda\big[h(x,\lambda+\beta_1)-h(x,\lambda+\beta_2)\big]\\
 &=\frac{D\lambda(\beta_2-\beta_1)}
 {(1+\lambda+\beta_1)(1+\lambda+\beta_2)}.
\end{aligned}
\end{equation}
Thus the gain decreases strictly with $\beta$ even if the firm
can prevent the entire loss of production.

Suppose that $(x,\lambda)\in\mathcal S_t^\beta$ for some $0<t<T$.
Testing \eqref{eq:application-obstacle} from below with $h$, we
deduce from Definition~\ref{def:viscosity} that for each $u\in[0,1]$,
\[
 0\geq G_\beta^u(x,\lambda)
 +\lambda\int_E\bigl(V^\beta-h\bigr)(t,x-z(1-\chi u),\lambda+\beta)\,m(\dd z)
 \geq G_\beta^u(x,\lambda).
\]
Hence $G_\beta(x,\lambda)>0$ implies $t_{\mathrm e}^\beta(x,\lambda)=T$.
On the other hand, if $G_\beta\leq0$ everywhere, $h$ solves
\eqref{eq:application-obstacle} and $V^\beta=h$ by
Corollary~\ref{cor:os-unique}.

Suppose now that we know only that $G_\beta(x,\lambda)<0$. To show that
immediate exit is optimal near maturity, we must rule out a gain
from any delay, however short. For this purpose we shall use the
following estimate.

\begin{lemma}\label{lem:short-gain}
Let $s=T-\delta$. Uniformly over all admissible pairs $(u,\tau)$
and $(x,\lambda,\beta)$ in compact subsets of
$\mathbb R\times\mathbb R^+\times[0,\infty)$, as $\delta\downarrow0$,
\begin{equation}\label{eq:short-gain}
J^\beta(s,x,\lambda;u,\tau)-h(x,\lambda)=\mathbb E\int_s^\tau\big[G_\beta^{u_r}(x,\lambda)
 +\partial_x G_\beta^{u_r}(x,\lambda)\mathcal M_r^u\big]\,\dd r
 +O(\delta \Delta_\tau),
\end{equation}
where $\Delta_\tau=\mathbb E(\tau-s)$ is the expected operating
time and $\mathcal M_t^u=\int_s^t(\sigma_0+\sigma_1u_r)\,\dd W_r$
is the Brownian integral in \eqref{eq:application-state}.
\end{lemma}

We postpone the proof of Lemma~\ref{lem:short-gain} to the end
of this subsection and first derive its consequences for the exit decision.

\begin{theorem}\label{thm:application-terminal}
Uniformly on compact subsets of $\mathbb R\times\mathbb R^+\times[0,\infty)$,
\begin{equation}\label{eq:application-expansion}
 V^\beta(T-\delta,x,\lambda)-h(x,\lambda)
 =\delta\bigl[G_\beta(x,\lambda)\bigr]^+ +O\bigl(\delta^{3/2}\bigr)
 \qquad(\delta\downarrow0).
\end{equation}
On each such set there are constants $C,\delta_0>0$ such that
\begin{equation}\label{eq:application-exact}
 G_\beta(x,\lambda)\leq-C\sqrt\delta
 \quad\Longrightarrow\quad (x,\lambda)\in\mathcal S_{T-\delta}^\beta,
 \qquad 0<\delta\leq\delta_0 .
\end{equation}
\end{theorem}

\begin{proof}
Put $s=T-\delta$. By Cauchy--Schwarz and Doob's inequality,
\[
 \mathbb E\int_s^\tau |\mathcal M_r^u|\,\dd r
 \leq\left(\Delta_\tau\,\delta\,
 \mathbb E\sup_{s\leq t\leq\tau}|\mathcal M_t^u|^2\right)^{1/2}
 \leq C\sqrt\delta\,\Delta_\tau .
\]
Since $\partial_xG_\beta^u$ is bounded on compact sets uniformly in
$u$, it follows from \eqref{eq:short-gain} that
\begin{equation}\label{eq:delay-bound}
 J^\beta(s,x,\lambda;u,\tau)-h(x,\lambda)
 \leq\big[G_\beta(x,\lambda)+C\sqrt\delta\big]\Delta_\tau.
\end{equation}
This proves \eqref{eq:application-exact}. Conversely, take a constant
effort $u$ attaining $G_\beta(x,\lambda)$ and let $\tau=T$. The
Brownian term in \eqref{eq:short-gain} then has mean zero, so that
\[
 J^\beta(s,x,\lambda;u,T)-h(x,\lambda)
 =\delta G_\beta(x,\lambda)+O(\delta^2).
\]
Comparing with immediate exit and taking suprema in
\eqref{eq:delay-bound}, we derive
\[
 \delta\bigl[G_\beta(x,\lambda)-C\delta\bigr]^+\leq V^\beta(T-\delta,x,\lambda)-h(x,\lambda)
 \leq \delta\bigl[G_\beta(x,\lambda)+C\sqrt\delta\bigr]^+,
\]
which yields \eqref{eq:application-expansion}.
\end{proof}

For $s=T-\delta$, we may also estimate the gain per unit of
expected operating time. Dividing \eqref{eq:delay-bound} by
$\Delta_\tau>0$ and using the same constant effort with $\tau=T$
for the lower bound, we obtain
\begin{equation}\label{eq:application-gain-rate}
 G_\beta(x,\lambda)-C\delta
 \leq\sup_{u,\tau:\,\Delta_\tau>0}
 \frac{J^\beta(s,x,\lambda;u,\tau)-h(x,\lambda)}{\Delta_\tau}
 \leq G_\beta(x,\lambda)+C\sqrt\delta .
\end{equation}
The supremum is positive precisely when $(x,\lambda)\in\mathcal C_s^\beta$.
For $G_\beta(x,\lambda)=0$ these bounds leave its sign undetermined.

Theorem~\ref{thm:application-terminal} allows us to answer the
question raised in the introduction.

\begin{corollary}\label{cor:application-strict}
Suppose that $R>c(H+A)+D\alpha\lambda_\infty$. For any
$0\leq\beta_1<\beta_2$ there are a nonempty open set
$O\subset\mathbb R\times\mathbb R^+$ and $\delta_0>0$ such that
\[
 O\subseteq\mathcal S_t^{\beta_2}\setminus\mathcal S_t^{\beta_1},
 \qquad T-\delta_0<t<T .
\]
\end{corollary}

\begin{proof}
For zero effort $u=0$, it follows from
\eqref{eq:application-residual} and dominated convergence that
\[
 \lim_{\lambda\downarrow0}\lim_{x\to+\infty}
 G_\beta^0(x,\lambda)=R-c(H+A)-D\alpha\lambda_\infty>0.
\]
Choose $0<\lambda<\lambda_\infty$ so small that
$G_{\beta_1}(x,\lambda)>0$ for some $x$. For this $\lambda$ the
intensity drift contribution and both jump terms in
\eqref{eq:application-residual} are nonpositive. Since
$(1+|x|)\operatorname{sech}^2x\to0$ as $x\to-\infty$, we have
\[
 \limsup_{x\to-\infty}G_{\beta_1}(x,\lambda)
 \leq-R-c(H-A-D)<0.
\]

Thus $G_{\beta_1}(\cdot,\lambda)$ changes sign, whereas
$G_{\beta_1}-G_{\beta_2}$ is positive and independent of $x$ by
\eqref{eq:application-beta}. By continuity we may choose $x$ with
$G_{\beta_2}(x,\lambda)<0<G_{\beta_1}(x,\lambda)$ and then a
relatively compact open neighborhood $O$ of this point with
$\sup_{\overline O}G_{\beta_2}<0<\inf_{\overline O}G_{\beta_1}$.
For all sufficiently small $\delta$, the supremum in
\eqref{eq:application-gain-rate} is positive for $\beta_1$ and
negative for $\beta_2$ throughout $\overline O$. Hence
$O\subseteq\mathcal S_{T-\delta}^{\beta_2}\setminus
\mathcal S_{T-\delta}^{\beta_1}$. In fact, for $\beta_2$ any strategy with
$\mathbb P(\tau>T-\delta)>0$ earns less than immediate exit on $O$.
\end{proof}

\begin{proof}[Proof of Lemma~\ref{lem:short-gain}]
Applying It\^o's formula to the discounted exit payoff, we obtain
\begin{equation}\label{eq:application-short-test}
 J^\beta(s,x,\lambda;u,\tau)-h(x,\lambda)
 =\mathbb E\int_s^\tau e^{-c(r-s)}
 G_\beta^{u_r}(X_{r-},\Lambda_{r-})\,\dd r.
\end{equation}
Indeed, $h$, $h_x$ and the volatility are bounded, so both
stochastic integrals have mean zero by \eqref{eq:os-intensity-moments}.
For a related representation of the gain from delaying dispatch,
see Wang and Pang~\cite[Lemma~3.3]{WangPang2026}.

Since $\Lambda_{t-}\leq(\lambda\vee\lambda_\infty)+\beta N_{t-}$
by \eqref{eq:intensity-positive} and $\tau-s\leq\delta$, compensation yields
\[
\begin{aligned}
 \mathbb E N_\tau
 &=\mathbb E\int_s^\tau\Lambda_{r-}\,\dd r
 \leq(\lambda\vee\lambda_\infty)\Delta_\tau
      +\beta\,\mathbb E\int_s^\tau N_{r-}\,\dd r\\
 &\leq(\lambda\vee\lambda_\infty)\Delta_\tau
      +\beta\delta\,\mathbb E N_\tau .
\end{aligned}
\]
Taking $\delta$ so small that $\beta\delta\leq1/2$ on the given
compact set, we obtain $\mathbb E N_\tau\leq
2(\lambda\vee\lambda_\infty)\Delta_\tau$.

Let $\bigl(\widehat X,\widehat\Lambda\bigr)$ evolve without jumps under
the same control and Brownian motion. The two paths agree before the
first shock. As \eqref{eq:application-residual} implies
$|G_\beta^u(x,\lambda)|\leq C(1+\lambda)$ uniformly in $x,u$, we have
\begin{equation}\label{eq:jump-cost}
\begin{aligned}
 \mathbb E\int_s^\tau
 \big|G_\beta^{u_r}(X_{r-},\Lambda_{r-})
 -G_\beta^{u_r}\bigl(\widehat X_r,\widehat\Lambda_r\bigr)\big|\,\dd r
 &\leq C\mathbb E\int_s^\tau\mathbf1_{\{N_r\geq1\}}(1+N_r)\,\dd r\\
 &\leq C\delta\,\mathbb E N_\tau\leq C\delta \Delta_\tau .
\end{aligned}
\end{equation}
Thus no moment of the loss is needed. For the continuous part,
Gronwall's and Doob's inequalities yield
\begin{equation}\label{eq:cont-stopped}
\begin{aligned}
 \mathbb E\sup_{s\leq t\leq\tau}|\widehat X_t-x|^2
 &\leq C\mathbb E\Biggl[(\tau-s)^2+\sup_{s\leq t\leq\tau}|\mathcal M_t^u|^2\Biggr]\\
 &\leq C\Biggl[\delta \Delta_\tau+
 \mathbb E\int_s^\tau(\sigma_0+\sigma_1u_r)^2\,\dd r\Biggr]\leq C \Delta_\tau .
\end{aligned}
\end{equation}
By dominated convergence in \eqref{eq:application-residual},
$\partial_x G_\beta^u$, $\partial_{xx}G_\beta^u$ and
$\partial_\lambda G_\beta^u$ are continuous and, for bounded
$\lambda,\beta$, bounded uniformly in $x,u$. Indeed, differentiating
$\tanh(x-z(1-\chi u))$ in $x$ introduces no factor of $z$.

Since $|\widehat\Lambda_t-\lambda|+1-e^{-c(t-s)}\leq C\delta$,
Taylor's formula in $x$ and \eqref{eq:cont-stopped} give
\[
\begin{aligned}
 &\mathbb E\int_s^\tau
 \big|e^{-c(r-s)}G_\beta^{u_r}\bigl(\widehat X_r,\widehat\Lambda_r\bigr)
 -G_\beta^{u_r}(x,\lambda)
 -\partial_x G_\beta^{u_r}(x,\lambda)\mathcal M_r^u\big|\,\dd r\\
 &\leq C\mathbb E\int_s^\tau\Bigl[
 \delta+|\widehat X_r-x|^2+|\widehat X_r-x-\mathcal M_r^u|\Bigr]\,\dd r\\
 &=C\mathbb E\int_s^\tau\Biggl[
 \delta+|\widehat X_r-x|^2+
 \bigg|\int_s^r\bigl(b_0u_\ell-\kappa\widehat X_\ell\bigr)\,\dd\ell\bigg|\Biggr]\dd r\\
 &\leq C\mathbb E\int_s^\tau\left[
 \delta+|\widehat X_r-x|^2+
 \int_s^r\bigl(1+|\widehat X_\ell-x|^2\bigr)\,\dd \ell\right]\dd r\\
 &\leq C\delta\left(\Delta_\tau+
 \mathbb E\sup_{s\leq t\leq\tau}|\widehat X_t-x|^2\right)
 \leq C\delta \Delta_\tau .
\end{aligned}
\]
Substituting this estimate and \eqref{eq:jump-cost} into
\eqref{eq:application-short-test}, we arrive at \eqref{eq:short-gain}.
\end{proof}

\subsection{Asymptotic behavior at a critical state}

In the proof of Corollary~\ref{cor:application-strict} we used
$G_{\beta_2}<0<G_{\beta_1}$ on $O$. We now consider a state
$(x_0,\lambda_0)$ at which $G_{\beta_0}(x_0,\lambda_0)=0$. By
\eqref{eq:application-beta},
\begin{equation}\label{eq:critical-gain}
 G_\beta(x_0,\lambda_0)
 =-\frac{D\lambda_0(\beta-\beta_0)}
 {(1+\lambda_0+\beta_0)(1+\lambda_0+\beta)}.
\end{equation}
For $\beta>\beta_0$ close to $\beta_0$, the loss per unit time is
of order $\beta-\beta_0$. To see how far the Brownian fluctuation
in \eqref{eq:short-gain} can offset this loss, consider
\[
 \varphi(x)=\sup_{0\leq\rho\leq1}\mathbb E\int_0^\rho\bigl(x+\widetilde W_\ell\bigr)\,\dd \ell,
\]
where $\rho$ ranges over stopping times of the augmented natural
filtration of a standard Brownian motion $\widetilde W$.
The continuation premium depends on the total gain
\begin{equation}\label{eq:brownian-total}
 M_*=\varphi(0)=\sup_{0\leq\rho\leq1}\mathbb E\int_0^\rho \widetilde W_\ell\,\dd \ell.
\end{equation}
For the exit threshold we shall use the gain per unit of expected time,
\begin{equation}\label{eq:brownian-rate}
 L_*=\sup_{\substack{0\leq\rho\leq1\\ \mathbb E\rho>0}}
        \frac{\mathbb E\int_0^\rho \widetilde W_\ell\,\dd \ell}{\mathbb E\rho}.
\end{equation}
Lamberton and Villeneuve~\cite[Section~2.1, Lemma~1]{LambertonVilleneuve2003}
show that the zero set of $\varphi$ is $(-\infty,x_{\mathrm B}]$ for some
$x_{\mathrm B}\in[-1,0)$. Since $\varphi(x)>0$ if and only if
$x+L_*>0$, we have $L_*=-x_{\mathrm B}$ and $0<M_*\leq L_*\leq1$.

The two suprema in \eqref{eq:brownian-total} and \eqref{eq:brownian-rate} remain unchanged
on adjoining an independent Poisson random measure. Indeed, for
any stopping time $\rho\leq1$ of the augmented joint filtration,
its section $\rho^\pi$ at almost every Poisson configuration $\pi$
is a Brownian stopping time. This follows by applying Fubini's theorem
to $\{\rho<\ell\}$ for rational $\ell$ and using right continuity. Hence
\begin{equation}\label{eq:brownian-joint-bound}
 \mathbb E\int_0^\rho \widetilde W_\ell\,\dd \ell
 \leq\mathbb E_\Pi\!\left[\min\bigl\{M_*,L_*\mathbb E_{\widetilde W}\rho^\pi\bigr\}\right]
 \leq\min\bigl\{M_*,L_*\mathbb E\rho\bigr\},
\end{equation}
where the inner expectation is over the Brownian paths. Conversely,
every Brownian stopping time remains admissible.

\begin{theorem}\label{thm:application-contact}
Suppose $G_{\beta_0}(x_0,\lambda_0)=0$ and
\begin{equation}\label{eq:application-slope}
 \partial_x G_{\beta_0}^u(x_0,\lambda_0)\ne0
 \quad\text{for every }u\in
 \underset{u'\in[0,1]}{\operatorname{arg\,max}}\,
                  G_{\beta_0}^{u'}(x_0,\lambda_0).
\end{equation}
Then on a neighborhood of $(x_0,\lambda_0,\beta_0)$ there are
$0<C_1\leq C_2<\infty$ such that
\begin{equation}\label{eq:application-contact}
 C_1\bigl[G_\beta(x,\lambda)^-\bigr]^2
 \leq T-t_{\mathrm e}^\beta(x,\lambda)
 \leq C_2\bigl[G_\beta(x,\lambda)^-\bigr]^2 .
\end{equation}
\end{theorem}

\begin{proof}
Since $\sigma_0>0$, it follows from \eqref{eq:application-slope},
continuity and compactness that $|\xi|\geq\underline{\xi}>0$ throughout a
neighborhood of $(x_0,\lambda_0,\beta_0)$, where
$\xi=(\sigma_0+\sigma_1u)\partial_x G_\beta^u(x,\lambda)$
and $u$ is any effort attaining $G_\beta(x,\lambda)$.
Taking this constant effort in Lemma~\ref{lem:short-gain} with
$s=T-\delta$, we obtain
\begin{equation}\label{eq:application-linear}
\begin{aligned}
 J^\beta(s,x,\lambda;u,\tau)-h(x,\lambda)
 &=G_\beta(x,\lambda)\Delta_\tau+
 \xi\,\mathbb E\int_s^\tau(W_r-W_s)\,\dd r+O(\delta \Delta_\tau)\\
 &=G_\beta(x,\lambda)\Delta_\tau+
 |\xi|\delta^{3/2}\mathbb E\int_0^\rho \widetilde W_\ell\,\dd \ell+O(\delta \Delta_\tau),
\end{aligned}
\end{equation}
where $\widetilde W_\ell=\operatorname{sgn}(\xi)(W_{s+\delta \ell}-W_s)/\sqrt\delta$ for $0\leq\ell\leq1$,
$\rho=(\tau-s)/\delta$ and $\Delta_\tau=\mathbb E(\tau-s)=\delta\mathbb E\rho$.
Here $\rho$ is a stopping time for the augmented joint filtration of $\widetilde W$
and the rescaled Poisson random measure. Conversely, for each Brownian
stopping time $\rho\leq1$, the firm may exit at $s+\delta\rho$.

For nearby $(x,\lambda,\beta)$, dividing \eqref{eq:application-linear} by
$\Delta_\tau>0$ and taking the supremum over Brownian stopping times
gives a lower bound of $G_\beta(x,\lambda)+\underline{\xi}L_*\sqrt\delta-C\delta$
by \eqref{eq:brownian-rate}. Thus, for small $\delta$, we deduce
from \eqref{eq:application-gain-rate} that
\begin{equation}\label{eq:application-rate-bounds}
 G_\beta(x,\lambda)+\tfrac12\underline{\xi}L_*\sqrt\delta
 \leq\sup_{u,\tau:\,\Delta_\tau>0}
 \frac{J^\beta(s,x,\lambda;u,\tau)-h(x,\lambda)}{\Delta_\tau}
 \leq G_\beta(x,\lambda)+C\sqrt\delta .
\end{equation}
By the observation following \eqref{eq:application-gain-rate} and
Proposition~\ref{prop:application-boundary}, this supremum is positive
if and only if $T-\delta<t_{\mathrm e}^\beta(x,\lambda)$. Hence
$t_{\mathrm e}^\beta(x,\lambda)=T$ if $G_\beta(x,\lambda)\geq0$.

If $G_\beta(x,\lambda)<0$, choose $C_1,C_2$ so that
$C\sqrt{C_1}<1<\tfrac12\underline{\xi}L_*\sqrt{C_2}$. Taking
$\delta=C_1[G_\beta(x,\lambda)^-]^2$ and then
$\delta=C_2[G_\beta(x,\lambda)^-]^2$ in \eqref{eq:application-rate-bounds},
we see that the supremum is respectively negative and positive.
Thus, on shrinking the neighborhood if necessary,
\[
 T-C_2[G_\beta(x,\lambda)^-]^2<t_{\mathrm e}^\beta(x,\lambda)
 \leq T-C_1[G_\beta(x,\lambda)^-]^2,
\]
which proves \eqref{eq:application-contact}.
\end{proof}

We now determine the leading coefficients at a fixed critical state.
Here we can weaken the slope condition in Theorem~\ref{thm:application-contact}
by requiring it for only one maximizing effort. Put
\[
 U_*=\{u\in[0,1]:G_{\beta_0}^u(x_0,\lambda_0)=0\},
 \qquad G_{x,*}(u)=\partial_xG_{\beta_0}^u(x_0,\lambda_0),
\]
where $G_{\beta_0}(x_0,\lambda_0)=0$. By \eqref{eq:application-residual},
the set of maximizers of $G_\beta^u(x_0,\lambda_0)$ is $U_*$ for every $\beta$, and
$\partial_xG_\beta^u(x_0,\lambda_0)=G_{x,*}(u)$. Consider the Brownian control and stopping problem
\begin{equation}\label{eq:active-value}
 \varphi_*(r)=\sup_{v,\rho}\mathbb E\int_0^\rho
       \bigl[r+G_{x,*}(v_\ell)M_\ell^v\bigr]\,\dd\ell,\qquad r\in\mathbb R,
\end{equation}
where $M_\ell^v=\int_0^\ell(\sigma_0+\sigma_1v_j)\,\dd\widetilde W_j$,
$v$ is predictable with values in $U_*$ and $\rho\leq1$ is a stopping
time, both with respect to the augmented Brownian filtration.
As in \eqref{eq:brownian-rate}, let
\begin{equation}\label{eq:active-rate}
 L(U_*)=\sup_{v,\rho:\,\mathbb E\rho>0}
 \frac{\mathbb E\int_0^\rho G_{x,*}(v_\ell)M_\ell^v\,\dd\ell}{\mathbb E\rho}.
\end{equation}
By Cauchy--Schwarz and Doob's inequality,
$\mathbb E\int_0^\rho |M_\ell^v|\,\dd\ell
\leq(\mathbb E\rho\,\mathbb E\sup_{\ell\leq\rho}|M_\ell^v|^2)^{1/2}
\leq 2(\sigma_0+\sigma_1)\mathbb E\rho$.
Thus $L(U_*)$ is finite and $\varphi_*(r)>0$ precisely when $r>-L(U_*)$.

\begin{theorem}\label{thm:sharp}
Suppose $G_{\beta_0}(x_0,\lambda_0)=0$ and $G_{x,*}(u)\ne0$ for at
least one $u\in U_*$. Then, uniformly for $\beta$ in bounded subsets
of $[0,\infty)$,
\begin{equation}\label{eq:sharp-premium}
 \frac{V^\beta(T-\delta,x_0,\lambda_0)-h(x_0,\lambda_0)}{\delta^{3/2}}
 =\varphi_*\!\left(\frac{G_\beta(x_0,\lambda_0)}{\sqrt\delta}\right)+o(1)
 \quad\text{as }\delta\downarrow0.
\end{equation}
In particular, for $\beta=\beta_0+a\sqrt\delta\geq0$ the limit is
$\varphi_*(-d_*a)$, where $a$ is fixed and
$d_*=D\lambda_0/(1+\lambda_0+\beta_0)^2$. Moreover,
\begin{equation}\label{eq:sharp-exit-time}
 \lim_{\beta\downarrow\beta_0}
 \frac{T-t_{\mathrm e}^\beta(x_0,\lambda_0)}{(\beta-\beta_0)^2}
 =\left(\frac{d_*}{L(U_*)}\right)^2 .
\end{equation}
\end{theorem}

\begin{proof}
We project the effort onto $U_*$ and then rescale time. For
\eqref{eq:sharp-premium} it would suffice to bound the loss by
$o(\delta^{3/2})$. To determine the exit threshold we shall divide
by $\Delta_\tau=\mathbb E(\tau-s)$, which can be arbitrarily small.
We therefore prove that the loss is $o(\sqrt\delta)\Delta_\tau$
uniformly in $\tau$.

Set $s=T-\delta$. Given $u\in\mathcal U_s$, let $\widehat u_t$ be
the nearest point of $U_*$ to $u_t$, choosing the smaller one in case
of a tie. This projection is nondecreasing and hence Borel measurable.
Since the term involving $\beta$ in \eqref{eq:application-residual}
is independent of $x$ and $u$, Lemma~\ref{lem:short-gain} gives
\begin{equation}\label{eq:sharp-difference}
\begin{aligned}
 &J^\beta(s,x_0,\lambda_0;u,\tau)-J^\beta(s,x_0,\lambda_0;\widehat u,\tau)\\
 &=-\mathscr E_\tau^u+\mathbb E\int_s^\tau
 \bigl[G_{x,*}(u_t)\mathcal M_t^u-G_{x,*}(\widehat u_t)\mathcal M_t^{\widehat u}\bigr]\,\dd t
 +O(\delta\Delta_\tau),
\end{aligned}
\end{equation}
where $\mathscr E_\tau^u=\mathbb E\int_s^\tau\mathscr E(u_t)\,\dd t$
and $\mathscr E(u)=G_{\beta_0}(x_0,\lambda_0)-G_{\beta_0}^u(x_0,\lambda_0)$.
The continuous function $\mathscr E$ is strictly positive away from
$U_*$. By compactness and uniform continuity of $G_{x,*}$, for each
$\varepsilon>0$ there exists $C_\varepsilon$ such that
\begin{equation}\label{eq:sharp-action-loss}
 |G_{x,*}(u)-G_{x,*}(\widehat u)|^2+\sigma_1^2|u-\widehat u|^2
 \leq\varepsilon^2+C_\varepsilon\mathscr E(u),\qquad u\in[0,1].
\end{equation}
By Doob's inequality and the It\^o isometry,
$\mathbb E\int_s^\tau|\mathcal M_t^u|^2\,\dd t\leq C\delta\Delta_\tau$
and
\[
 \mathbb E\int_s^\tau|\mathcal M_t^u-\mathcal M_t^{\widehat u}|^2\,\dd t
 \leq4\delta\sigma_1^2\mathbb E\int_s^\tau|u_t-\widehat u_t|^2\,\dd t
 \leq4\delta(\varepsilon^2\Delta_\tau+C_\varepsilon\mathscr E_\tau^u).
\]
It follows from \eqref{eq:sharp-action-loss} and the Cauchy--Schwarz
and Young inequalities that
\begin{equation}\label{eq:sharp-young}
\begin{aligned}
 &\mathbb E\int_s^\tau
 |G_{x,*}(u_t)\mathcal M_t^u-G_{x,*}(\widehat u_t)\mathcal M_t^{\widehat u}|\,\dd t\\
 &\leq \left(\mathbb E\int_s^\tau|G_{x,*}(u_t)-G_{x,*}(\widehat u_t)|^2\,\dd t\right)^{1/2}
       \left(\mathbb E\int_s^\tau|\mathcal M_t^u|^2\,\dd t\right)^{1/2}\\
 &\quad+C\left(\Delta_\tau\mathbb E\int_s^\tau
        |\mathcal M_t^u-\mathcal M_t^{\widehat u}|^2\,\dd t\right)^{1/2}\\
 &\leq C(\varepsilon^2\Delta_\tau+C_\varepsilon\mathscr E_\tau^u)^{1/2}
                   (\delta\Delta_\tau)^{1/2}
 \leq\tfrac12\mathscr E_\tau^u+
       (C\varepsilon\sqrt\delta+C_\varepsilon\delta)\Delta_\tau .
\end{aligned}
\end{equation}
Substituting \eqref{eq:sharp-young} into \eqref{eq:sharp-difference},
we obtain, with the initial data suppressed,
\[
 0\leq\sup_{u\in\mathcal U_s}J^\beta(u,\tau)
       -\sup_{u\in\mathcal U_s:\,u_t\in U_*}J^\beta(u,\tau)
 \leq (C\varepsilon\sqrt\delta+C_\varepsilon\delta)\Delta_\tau .
\]
Letting first $\delta\downarrow0$ and then $\varepsilon\downarrow0$
after division by $\sqrt\delta\,\Delta_\tau$ proves the asserted
estimate when $\Delta_\tau>0$. For $\tau=s$ it is immediate.

For $U_*$-valued $u$, put $v_\ell=u_{s+\delta\ell}$,
$\rho=(\tau-s)/\delta$ and $\widetilde W_\ell=(W_{s+\delta\ell}-W_s)/\sqrt\delta$.
Since $\mathcal M_{s+\delta\ell}^u=\sqrt\delta M_\ell^v$, we deduce
from \eqref{eq:short-gain} that
\begin{equation}\label{eq:sharp-reduction}
\begin{aligned}
 J^\beta(u,\tau)-h(x_0,\lambda_0)
 &=G_\beta(x_0,\lambda_0)\Delta_\tau
 +\delta^{3/2}\mathbb E\int_0^\rho G_{x,*}(v_\ell)M_\ell^v\,\dd\ell
 +O(\delta\Delta_\tau).
\end{aligned}
\end{equation}
Here $v,\rho$ may also depend on the independent rescaled Poisson
measure. Conditioning on its configuration leaves both suprema
\eqref{eq:active-value} and \eqref{eq:active-rate} unchanged.
Indeed, almost every section gives a Brownian predictable control
and a Brownian stopping time, as in \eqref{eq:brownian-joint-bound}.
For simple predictable integrands, taking sections of predictable
rectangles commutes with stochastic integration. The assertion for
$v$ and $M^v$ follows by $L^2$ approximation, the It\^o isometry
and Fubini's theorem along a subsequence. For
\eqref{eq:active-rate} we apply the bound $L(U_*)\mathbb E_{\widetilde W}\rho^\pi$
on each section before integrating over $\pi$. Conversely, every
Brownian pair is admissible after reversing the time change.

Since $\Delta_\tau=\delta\mathbb E\rho\leq\delta$, the projection
estimate and \eqref{eq:sharp-reduction} give
\[
\begin{aligned}
 \frac{V^\beta(s,x_0,\lambda_0)-h(x_0,\lambda_0)}{\delta^{3/2}}
 &=\sup_{v,\rho}\mathbb E\int_0^\rho\left[
      \frac{G_\beta(x_0,\lambda_0)}{\sqrt\delta}
      +G_{x,*}(v_\ell)M_\ell^v\right]\dd\ell+o(1)\\
 &=\varphi_*\!\left(\frac{G_\beta(x_0,\lambda_0)}{\sqrt\delta}\right)+o(1).
\end{aligned}
\]
This proves \eqref{eq:sharp-premium}. For $\beta=\beta_0+a\sqrt\delta$
the argument of $\varphi_*$ tends to $-d_*a$ by \eqref{eq:critical-gain}.
The asserted limit follows since $\varphi_*$ is $1$-Lipschitz.

For $\mathbb E\rho>0$ we divide \eqref{eq:sharp-reduction} by
$\delta\mathbb E\rho$ before taking suprema. The projection error
is now $o(\sqrt\delta)$ uniformly in $\rho$. In view of
\eqref{eq:active-rate}, we obtain
\begin{equation}\label{eq:sharp-rate}
\begin{aligned}
 &\sup_{u,\tau:\,\Delta_\tau>0}
 \frac{J^\beta(u,\tau)-h(x_0,\lambda_0)}{\Delta_\tau}\\
 &\quad=G_\beta(x_0,\lambda_0)+\sqrt\delta
 \sup_{v,\rho:\,\mathbb E\rho>0}
 \frac{\mathbb E\int_0^\rho G_{x,*}(v_\ell)M_\ell^v\,\dd\ell}
      {\mathbb E\rho}+o(\sqrt\delta)\\
 &\quad=G_\beta(x_0,\lambda_0)+L(U_*)\sqrt\delta+o(\sqrt\delta).
\end{aligned}
\end{equation}
\begin{samepage}
Taking a constant $u\in U_*$ with $G_{x,*}(u)\ne0$ and using
Brownian symmetry gives $L(U_*)\geq
|G_{x,*}(u)|(\sigma_0+\sigma_1u)L_*>0$. Likewise $\varphi_*(0)>0$.
\end{samepage}

Let $\delta=a(\beta-\beta_0)^2$ with $a>0$ and $\beta>\beta_0$.
Dividing \eqref{eq:sharp-rate} by $\beta-\beta_0$ and using
\eqref{eq:critical-gain} gives the limit $-d_*+\sqrt a\,L(U_*)$.
For $0<a_-<(d_*/L(U_*))^2<a_+$ the gain per unit time is therefore
negative at $a_-$ and positive at $a_+$ for $\beta$ close to $\beta_0$.
By Proposition~\ref{prop:application-boundary},
\[
 a_-\leq\frac{T-t_{\mathrm e}^\beta(x_0,\lambda_0)}{(\beta-\beta_0)^2}<a_+ .
\]
Letting $a_-$ and $a_+$ approach $(d_*/L(U_*))^2$ proves
\eqref{eq:sharp-exit-time}.
\end{proof}

\begin{remark}
If $U_*=\{u_*\}$, Brownian symmetry gives
$\varphi_*(r)=|\xi_*|\varphi(r/|\xi_*|)$, where
$\xi_*=(\sigma_0+\sigma_1u_*)G_{x,*}(u_*)\ne0$. In particular,
\[
 V^{\beta_0}(T-\delta,x_0,\lambda_0)-h(x_0,\lambda_0)
 \sim |\xi_*|M_*\delta^{3/2}.
\]
Since $L(U_*)=|\xi_*|L_*$, it follows from \eqref{eq:sharp-exit-time} that
\[
 T-t_{\mathrm e}^\beta(x_0,\lambda_0)
 \sim\left(\frac{d_*}{|\xi_*|L_*}\right)^2(\beta-\beta_0)^2
 \quad\text{as }\beta\downarrow\beta_0 .
\]
The factor $M_*=\varphi(0)$ also occurs in the expansion of
Lamberton and Villeneuve~\cite[Theorem~1]{LambertonVilleneuve2003}.
Recall that $-L_*$ is the right endpoint of the zero set of $\varphi$.
The positive constant $L_*$ appears in the expansion of the American
put boundary in Bouselmi and Lamberton~\cite[Theorem~4.7]{BouselmiLamberton2016}
when the limiting boundary lies below the strike and the jump
measure has no atom at the log-return taking that boundary to the strike.
\end{remark}

\begin{example}\label{ex:active-efforts}
We give an example in which no constant effort attains the leading
term in \eqref{eq:sharp-premium} at $\beta=\beta_0$.
Take $\chi=1$, $\sigma_1=0$, $x_0=-1$ and $\lambda_0=\lambda_\infty$.
The part of $G_{\beta_0}^u(-1,\lambda_0)$ depending on $u$ is
$F_*(u)-ku^2$, where
\[
 F_*(u)=Ab_0u\operatorname{sech}^2(1)
 +A\lambda_0\int_E\tanh\bigl(-1-z(1-u)\bigr)m(\dd z).
\]
Choose
\[
 k=\min_{0\leq u<1}\frac{F_*(1)-F_*(u)}{1-u^2}.
\]
Indeed, the quotient is positive and continuous, and by Fatou's
lemma and \eqref{eq:heavy-law} its lower limit as $u\uparrow1$ is at
least $\tfrac12 A\lambda_0\operatorname{sech}^2(1)\int_E z\,m(\dd z)=\infty$.
Hence the minimum is attained at some $u_0<1$, and
$F_*(u)-ku^2\leq F_*(1)-k$ with equality at $u_0$ and $1$.

For large $R$, choose $\kappa>0$ so that $G_{\beta_0}(-1,\lambda_0)=0$.
This is possible since the terms involving $R,\kappa$ are
$-R\tanh 1+A\kappa\operatorname{sech}^2(1)$.
Their contribution to $G_{x,*}(u)$ is
$[R+A\kappa(2\tanh 1-1)]\operatorname{sech}^2(1)$.
The remaining terms are bounded independently of $R,\kappa,u$.
Thus $G_{x,*}$ is positive. By \eqref{eq:application-residual} its
dependence on $u$ is through
\[
 2Ab_0u\tanh(1)\operatorname{sech}^2(1)
 +A\lambda_0\int_E\operatorname{sech}^2(1+z(1-u))\,m(\dd z),
\]
which is strictly increasing.

Let $\rho_*$ attain $M_*$ in \eqref{eq:brownian-total}. Such a time
exists since the integrated Brownian motion is continuous with
integrable supremum in absolute value~\cite[Chapter~I]{PeskirShiryaev2006}.
Take $v_\ell=1$ when $\widetilde W_\ell\geq0$ and $v_\ell=u_0$ otherwise.
Then $M_\ell^v=\sigma_0\widetilde W_\ell$ and
\begin{equation}\label{eq:active-strict}
\begin{aligned}
 \varphi_*(0)
 &\geq\sigma_0G_{x,*}(1)M_*+
 \sigma_0\bigl[G_{x,*}(1)-G_{x,*}(u_0)\bigr]
 \mathbb E\int_0^{\rho_*}\widetilde W_\ell^-\,\dd\ell\\
 &>\sigma_0G_{x,*}(1)M_*
 =\max_{u\in U_*}\sigma_0|G_{x,*}(u)|M_* .
\end{aligned}
\end{equation}
Here $\mathbb P(\rho_*>0)>0$ since $M_*>0$, and Brownian paths take
negative values arbitrarily close to zero a.s.

The projection in the proof of Theorem~\ref{thm:sharp} preserves
constant efforts. Let $s=T-\delta$ and hold $u$ constant up to exit.
By \eqref{eq:sharp-reduction} and Brownian symmetry,
\[
\begin{aligned}
 \lim_{\delta\downarrow0}
 \frac{\displaystyle\sup_{u\in[0,1],\,\tau\in\mathcal T^s_{[s,T]}}
 J^{\beta_0}(s,x_0,\lambda_0;u,\tau)-h(x_0,\lambda_0)}
      {\delta^{3/2}}
 &=\max_{u\in U_*}\sigma_0|G_{x,*}(u)|M_*\\
 &<\varphi_*(0),
\end{aligned}
\]
where the strict inequality follows from \eqref{eq:active-strict}.
Thus the improvement persists even if a different constant effort
is chosen for each remaining horizon.
\end{example}

\paragraph*{Declarations.}
The funder provided financial support only and had no role in the design of
the study, the analysis or interpretation of the results, the writing
of the manuscript or the decision to submit it for publication.
The authors have no relevant financial or non-financial interests
to disclose.
During the preparation of this work, the authors used ChatGPT (OpenAI)
to assist with literature searches, the development and checking of
mathematical arguments, including those in Theorem~\ref{thm:sharp}
and Example~\ref{ex:active-efforts}, and the drafting and editing of
the manuscript. The authors take responsibility for the content
of the article.

\begingroup
\hypersetup{urlcolor=black}

\endgroup

\begin{thebibliography}{99}
\small
\setlength{\itemsep}{1.6pt}
\setlength{\parsep}{0pt}

\bibitem{AgostinoMastrolia2026}
I.~Agostino and T.~Mastrolia,
Approximation of singular-stopping control driven by Hawkes processes via rescaled MDPs.
Preprint, \href{https://arxiv.org/abs/2602.05025v1}{arXiv:2602.05025v1} (\href{https://doi.org/10.48550/arXiv.2602.05025}{2026}).

\bibitem{Alvarez1999}
L.H.R.~Alvarez,
Optimal exit and valuation under demand uncertainty: A real options approach.
\emph{European J. Oper. Res.} \textbf{114} (1999) \href{https://doi.org/10.1016/S0377-2217(98)00259-8}{320--329}.

\bibitem{BarlesImbert2008}
G.~Barles and C.~Imbert,
Second-order elliptic integro-differential equations: viscosity solutions' theory revisited.
\emph{Ann. Inst. H. Poincar\'e Anal. Non Lin\'eaire} \textbf{25} (2008) \href{https://doi.org/10.1016/j.anihpc.2007.02.007}{567--585}.

\bibitem{BayraktarYao2024}
E.~Bayraktar and S.~Yao,
Stochastic control/stopping problem with expectation constraints.
\emph{Stochastic Process. Appl.} \textbf{176} (2024) \href{https://doi.org/10.1016/j.spa.2024.104430}{104430}.

\bibitem{BensoussanChevalierRoignant2024}
A.~Bensoussan and B.~Chevalier-Roignant,
Stochastic control for diffusions with self-exciting jumps: an overview.
\emph{Math. Control Relat. Fields} \textbf{14} (2024) \href{https://doi.org/10.3934/mcrf.2024038}{1452--1476}.

\bibitem{BouchardTouzi2011}
B.~Bouchard and N.~Touzi,
Weak dynamic programming principle for viscosity solutions.
\emph{SIAM J. Control Optim.} \textbf{49} (2011) \href{https://doi.org/10.1137/090752328}{948--962}.

\bibitem{BouselmiLamberton2016}
A.~Bouselmi and D.~Lamberton,
The critical price of the American put near maturity in the jump diffusion model.
\emph{SIAM J. Financial Math.} \textbf{7} (2016) \href{https://doi.org/10.1137/140965910}{236--272}.

\bibitem{BremaudMassoulie1996}
P.~Br\'emaud and L.~Massouli\'e,
Stability of nonlinear Hawkes processes.
\emph{Ann. Probab.} \textbf{24} (1996) \href{https://doi.org/10.1214/aop/1065725193}{1563--1588}.

\bibitem{ChenBian2021}
Y.~Chen and B.~Bian,
Optimal dividend policy in an insurance company with contagious arrivals of claims.
\emph{Math. Control Relat. Fields} \textbf{11} (2021) \href{https://doi.org/10.3934/mcrf.2020024}{1--22}.

\bibitem{ChenSongYiYin2013}
X.~Chen, Q.~Song, F.~Yi and G.~Yin,
Characterization of stochastic control with optimal stopping in a Sobolev space.
\emph{Automatica J. IFAC} \textbf{49} (2013) \href{https://doi.org/10.1016/j.automatica.2013.02.040}{1654--1662}.

\bibitem{ChenYi2012}
X.~Chen and F.~Yi,
A problem of singular stochastic control with optimal stopping in finite horizon.
\emph{SIAM J. Control Optim.} \textbf{50} (2012) \href{https://doi.org/10.1137/110832264}{2151--2172}.

\bibitem{ChevalierEtAl2015}
E.~Chevalier, V.~Ly Vath, A.~Roch and S.~Scotti,
Optimal exit strategies for investment projects.
\emph{J. Math. Anal. Appl.} \textbf{425} (2015) \href{https://doi.org/10.1016/j.jmaa.2014.12.029}{666--694}.

\bibitem{ColeEtAl2017}
M.A.~Cole, R.J.R.~Elliott, T.~Okubo and E.~Strobl,
Pre-disaster planning and post-disaster aid: Examining the impact of the Great East Japan Earthquake.
\emph{Int. J. Disaster Risk Reduct.} \textbf{21} (2017) \href{https://doi.org/10.1016/j.ijdrr.2016.12.015}{291--302}.

\bibitem{ColeEtAl2019}
M.A.~Cole, R.J.R.~Elliott, T.~Okubo and E.~Strobl,
Natural disasters and spatial heterogeneity in damages: The birth, life and death of manufacturing plants.
\emph{J. Econ. Geogr.} \textbf{19} (2019) \href{https://doi.org/10.1093/jeg/lbx037}{373--408}.

\bibitem{CrandallIshiiLions1992}
M.G.~Crandall, H.~Ishii and P.-L.~Lions,
User's guide to viscosity solutions of second order partial differential equations.
\emph{Bull. Amer. Math. Soc. (N.S.)} \textbf{27} (1992) \href{https://doi.org/10.1090/S0273-0979-1992-00266-5}{1--67}.

\bibitem{DeAngelisMilazzo2023}
T.~De Angelis and A.~Milazzo,
Dynamic programming principle for classical and singular stochastic control with discretionary stopping.
\emph{Appl. Math. Optim.} \textbf{88} (2023) \href{https://doi.org/10.1007/s00245-023-09975-3}{7}.

\bibitem{Dumitrescu2016}
R.~Dumitrescu, M.-C.~Quenez and A.~Sulem,
A weak dynamic programming principle for combined optimal stopping/stochastic control
with $\mathcal E^f$-expectations.
\emph{SIAM J. Control Optim.} \textbf{54} (2016) \href{https://doi.org/10.1137/15M1027012}{2090--2115}.

\bibitem{FlemingSoner2006}
W.H.~Fleming and H.M.~Soner,
\emph{Controlled Markov Processes and Viscosity Solutions}, 2nd ed.
Springer, New York (\href{https://doi.org/10.1007/0-387-31071-1}{2006}).

\bibitem{GaigiEtAl2025}
M.~Ga\"igi, V.~Ly Vath and S.~Scotti,
Optimal harvesting under uncertain environment with clusters of catastrophes.
\emph{J. Econom. Dynam. Control} \textbf{179} (2025) \href{https://doi.org/10.1016/j.jedc.2025.105165}{105165}.

\bibitem{GoldysWu2016}
B.~Goldys and W.~Wu,
Dynamic programming principle for stochastic control problems driven by general L\'evy noise.
\emph{Stoch. Anal. Appl.} \textbf{34} (2016) \href{https://doi.org/10.1080/07362994.2016.1207189}{1083--1093}.

\bibitem{Hawkes1971}
A.G.~Hawkes,
Spectra of some self-exciting and mutually exciting point processes.
\emph{Biometrika} \textbf{58} (1971) \href{https://doi.org/10.1093/biomet/58.1.83}{83--90}.

\bibitem{IkedaWatanabe1989}
N.~Ikeda and S.~Watanabe,
\emph{Stochastic Differential Equations and Diffusion Processes}, 2nd ed.
North-Holland, Amsterdam, and Kodansha, Tokyo (1989).

\bibitem{KaratzasShreve1998}
I.~Karatzas and S.E.~Shreve,
\emph{Methods of Mathematical Finance}.
Springer, New York (\href{https://doi.org/10.1007/978-1-4939-6845-9}{1998}).

\bibitem{LambertonVilleneuve2003}
D.~Lamberton and S.~Villeneuve,
Critical price near maturity for an American option on a dividend-paying stock.
\emph{Ann. Appl. Probab.} \textbf{13} (2003) \href{https://doi.org/10.1214/aoap/1050689604}{800--815}.

\bibitem{LaubLeeTaimre2021}
P.J.~Laub, Y.~Lee and T.~Taimre,
\emph{The Elements of Hawkes Processes}.
Springer, Cham (\href{https://doi.org/10.1007/978-3-030-84639-8}{2021}).

\bibitem{LiWangXi}
J.~Li, C.~Wang and F.~Xi,
Dynamic programming and near-optimal feedback control for Hawkes jump-diffusions.
Preprint, \href{https://arxiv.org/abs/2612.34616v1}{arXiv:2612.34616v1} (\href{https://doi.org/10.48550/arXiv.2612.34616}{2026}).

\bibitem{Ogata1988}
Y.~Ogata,
Statistical models for earthquake occurrences and residual analysis for point processes.
\emph{J. Amer. Statist. Assoc.} \textbf{83} (1988) \href{https://doi.org/10.1080/01621459.1988.10478560}{9--27}.

\bibitem{OksendalSulem2019}
B.~\O{}ksendal and A.~Sulem,
\emph{Applied Stochastic Control of Jump Diffusions}, 3rd ed.
Springer, Cham (\href{https://doi.org/10.1007/978-3-030-02781-0}{2019}).

\bibitem{Pemy2014}
M.~Pemy,
Optimal stopping of Markov switching L\'evy processes.
\emph{Stochastics} \textbf{86} (2014) \href{https://doi.org/10.1080/17442508.2013.797422}{341--369}.

\bibitem{PeskirShiryaev2006}
G.~Peskir and A.~Shiryaev,
\emph{Optimal Stopping and Free-Boundary Problems}.
Birkh\"auser, Basel (\href{https://doi.org/10.1007/978-3-7643-7390-0}{2006}).

\bibitem{Pham1997}
H.~Pham,
Optimal stopping, free boundary, and American option in a jump-diffusion model.
\emph{Appl. Math. Optim.} \textbf{35} (1997) \href{https://doi.org/10.1007/BF02683325}{145--164}.

\bibitem{Pham1998}
H.~Pham,
Optimal stopping of controlled jump diffusion processes: a viscosity solution approach.
\emph{J. Math. Systems Estim. Control} \textbf{8} (1998) 1--27.

\bibitem{SakhandaRicaldeGuerrero2026}
D.~Sakhanda and J.H.~Ricalde-Guerrero,
Stochastic optimal control of Hawkes jump-diffusion systems.
Preprint, \href{https://arxiv.org/abs/2608.29473v1}{arXiv:2608.29473v1} (\href{https://doi.org/10.48550/arXiv.2608.29473}{2026}).

\bibitem{ShaoTian2021}
J.~Shao and T.~Tian,
Optimal stopping problem for jump-diffusion processes with regime-switching.
\emph{Nonlinear Anal. Hybrid Syst.} \textbf{41} (2021) \href{https://doi.org/10.1016/j.nahs.2021.101029}{101029}.

\bibitem{WangPang2026}
S.~Wang and G.~Pang,
Optimal dispatching of linear Hawkes processes.
Preprint, \href{https://arxiv.org/abs/2612.09778v2}{arXiv:2612.09778v2} (\href{https://doi.org/10.48550/arXiv.2612.09778}{2026}).

\bibitem{Yamazaki2015}
K.~Yamazaki,
Contraction options and optimal multiple-stopping in spectrally negative L\'evy models.
\emph{Appl. Math. Optim.} \textbf{72} (2015) \href{https://doi.org/10.1007/s00245-014-9274-0}{147--185}.

\end{thebibliography}
\end{document}